\documentclass[11pt, a4paper]{amsart}
\usepackage{amssymb, array, amsmath, amscd, pdfpages, enumerate, amsthm, setspace,mathtools}

\usepackage[utf8]{inputenc}
\usepackage{amssymb}
\usepackage{bm}
\usepackage{overpic}
\usepackage[colorlinks=true,allcolors=magenta]{hyperref}
\usepackage{xcolor}
\usepackage{graphicx} 
\usepackage{ifthen}
\usepackage[capitalize,noabbrev]{cleveref}
\usepackage{algorithmic}
\usepackage{enumerate, setspace, euscript, enumitem}

\newfont{\roma}{cmr10 scaled 1200}
\renewcommand{\cline}{{\mathbb C}}

\newcommand{\nline}  {{\mathbb N}}
\newcommand{\rline}  {{\mathbb R}}

\newcommand{\dd}   {{\rm d}\hbox{\hskip 0.5pt}}

\newcommand{\Dscr} {{\mathcal D}}

\newcommand{\Lscr} {{\mathcal L}}

\newcommand{\mm}    {{\hbox{\hskip 0.5pt}}}
\newcommand{\m}     {{\hbox{\hskip 1pt}}}

\newcommand{\bluff} {{\hbox{\raise 15pt \hbox{\mm}}}}
\newcommand{\sbluff}{{\hbox{\raise  7pt \hbox{\mm}}}}

\newcommand{\FORALL} {{\hbox{$\hskip 11mm \forall \;$}}}

\renewcommand{\Re}   {{\rm Re\,}}

\newcommand{\bbm}[1]{\left[\begin{matrix} #1 \end{matrix}\right]}

\newcommand{\Dom}{D}
\newcommand{\eps}{\varepsilon}

\DeclareMathOperator{\re}{Re}

\DeclareMathOperator{\diagonal}{diag}

\newcommand*{\C}{{\mathbb{C}}}     
\newcommand*{\R}{{\mathbb{R}}}     
     
\newcommand*{\N}{{\mathbb{N}}}     

\newcommand{\conj}[1]{\overline{#1}}

\newcommand*{\Lin}{{\mathcal{L}}}   
\newcommand{\ran}{{\mathcal{R}}}   
\renewcommand{\ker}{{\mathcal{N}}}

\newcommand*{\abs}[1]{\lvert#1\rvert}
\newcommand*{\norm}[1]{\lVert#1\rVert}
\newcommand*{\set}[1]{\{#1\}}
\newcommand*{\setm}[2]{\{\,#1\mid#2\,\}}   
\newcommand*{\iprod}[2]{\langle#1,#2\rangle}    
    
\newcommand*{\Norm}[2][default]{\ifthenelse{\equal{#1}{default}}{\left\lVert#2\right\rVert}{\ldelim{#1}{\lVert}#2\rdelim{#1}{\rVert}}}

\newcommand*{\ldelim}[2]{\csname#1l\endcsname#2}   
\newcommand*{\rdelim}[2]{\csname#1r\endcsname#2}   
\newcommand*{\mdelim}[2]{\csname#1m\endcsname#2}   

  \newcommand{\pmat}[1]{\begin{bmatrix}#1\end{bmatrix}}
\newcommand{\pmatsmall}[1]{\begin{bsmallmatrix}#1\end{bsmallmatrix}}

\newcommand{\eq}[1]{\begin{align*}#1\end{align*}}
\newcommand{\eqn}[1]{\begin{align}#1\end{align}}
\newcommand{\ieq}[1]{$#1$}

\newcommand{\gs}{\sigma}
\newcommand{\ga}{\alpha}
\newcommand{\gb}{\beta}
\renewcommand{\gg}{\gamma}

\newcommand{\gl}{\lambda}
\newcommand{\gw}{\omega}

\newcommand{\inv}{^{-1}}

\newcommand{\citel}[2]{\cite[#2]{#1}}

\renewcommand{\pmat}[1]{\begin{bmatrix}#1\end{bmatrix}}
\renewcommand{\pmatsmall}[1]{\begin{bsmallmatrix}#1\end{bsmallmatrix}}

\renewcommand{\pmat}[1]{\begin{bmatrix}#1\end{bmatrix}}
\renewcommand{\pmatsmall}[1]{\begin{bsmallmatrix}#1\end{bsmallmatrix}}

\renewcommand{\ran}{\textup{Ran}}
\renewcommand{\ker}{\textup{Ker}}

\newcommand*{\dda}[3][1]{\ifthenelse{\equal{#1}{1}}{\frac{d#3}{d#2}}{\frac{d^{#1}#3}{d#2^{#1}}}}
\newcommand*{\ddb}[2][1]{\ifthenelse{\equal{#1}{1}}{\frac{d}{d#2}}{\frac{d^{#1}}{d#2^{#1}}}}
\newcommand*{\pd}[3][1]{\ifthenelse{\equal{#1}{1}}{\frac{\partial{#2}}{\partial{#3}}}{\frac{\partial^{#1}{#2}}{\partial#3^{#1}}}}
\newcommand*{\pdb}[2][1]{\ifthenelse{\equal{#1}{1}}{\frac{\partial}{\partial{#2}}}{\frac{\partial^{#1}}{\partial#2^{#1}}}}

\newcommand{\detailTOCHECK}[1]{{\color{gray}#1}}
\renewcommand{\detailTOCHECK}[1]{}

\newcommand{\ggu}{\gg_2}
\newcommand{\ggy}{\gg_1}

\newcommand{\Aci}{a_c}
\newcommand{\Bci}{b_c}
\newcommand{\Cci}{c_c}
\newcommand{\Dci}{d_c}
\newcommand{\CONTRinner}{$(\Aci,\Bci,\Cci,\Dci)$}

\newcommand{\Acl}{A_{cl}}

\newcommand{\Xcl}{X_{cl}}

\newcommand{\PLANT}{$(A,B,C)$}
\newcommand{\PLANTfilter}{$(A_F,B_F,C_F)$}
\newcommand{\PLANTtransformed}{$(A_T,B_T,C_T)$}

\newtheorem{theorem}{Theorem}[section]
\newtheorem{lemma}[theorem]{Lemma}

\newtheorem{assumption}[theorem]{Assumption}
\theoremstyle{definition}
\newtheorem{definition}[theorem]{Definition}
\newtheorem{remark}[theorem]{Remark}

\numberwithin{equation}{section}

\crefname{proposition}{Proposition}{Propositions}
\Crefname{proposition}{Proposition}{Propositions}
\crefname{lemma}{Lemma}{Lemmas}
\Crefname{lemma}{Lemma}{Lemmas}
\crefname{corollary}{Corollary}{Corollaries}
\Crefname{corollary}{Corollary}{Corollaries}
\crefname{definition}{Definition}{Definitions}
\Crefname{definition}{Definition}{Definitions}
\crefname{remark}{Remark}{Remarks}
\Crefname{remark}{Remark}{Remarks}
\crefname{example}{Example}{Examples}
\Crefname{example}{Example}{Examples}
\crefname{assumption}{Assumption}{Assumptions}
\Crefname{assumption}{Assumption}{Assumptions}

\begin{document}

\title[Reduced-Order Control of Parabolic Systems]{Reduced-Order Control of Parabolic Systems with Unbounded Input and Output Operators}

\author[V.~Natarajan]{Vivek Natarajan}
\address[V.~Natarajan]{Centre for Systems and Control, Indian Institute of Technology Bombay, Mumbai, 400076, India}
  \email{vivek.natarajan@iitb.ac.in}

\author[L.~Paunonen]{Lassi Paunonen}
\address[L.~Paunonen]{Mathematics Research Centre, Tampere University, P.O.~ Box 553, 33101 Tampere, Finland}
 \email{lassi.paunonen@tuni.fi}

\thanks{This work was supported by the Research Council of Finland Grant number 349002.}

\thispagestyle{plain}

\begin{abstract}
We address the problem of designing a finite-dimensional  reduced-order  controller to stabilize an abstract parabolic PDE system with unbounded control and observation operators.
Our controller structure involves low-pass filters in the input and output channels. The remaining main part of the controller is designed by applying an established Galerkin approximation based controller design algorithm to an extended system where the two filters are in cascade with the PDE system. We prove that the resulting finite-dimensional controller stabilises the closed-loop system and is robust to a class of perturbations provided that the order of the Galerkin approximation and the reduction order are sufficiently large. In the case of highly unbounded control and observation operators our controller design utilises a new state transformation of the extended system. We use our results to design low-dimensional stabilising controllers for one and two-dimensional reaction-convection-diffusion equations.
\end{abstract}


\maketitle

\section{Introduction}
\label{sec:intro}

Designing finite-dimensional output feedback controllers for stabilizing infinite-dimensional systems is a problem of fundamental interest. Several works have addressed this problem for linear infinite-dimensional systems in an abstract setting under certain assumptions on the state, control and observation operators, see for instance \cite{Bal86}, \cite{Cur03}, \cite{GibAda91}, \cite{Ito90}, \cite{Mor94}, \cite{Mor01}, \cite{PauPha20}, \cite{PauPha21}, \cite{Sak84}, \cite{Sch83} which consider bounded control and observation operators and \cite{Cur84}, \cite{CurSal86}, \cite{JiLas98}, \cite{Las95}, which consider unbounded control/observation operators. More recently, many works have addressed the same problem for specific parabolic PDEs by considering bounded and/or unbounded control and observation operators, see for instance \cite{HuhPau22}, \cite{KatFri20a}, \cite{KatFri21a}, \cite{LhaPri22b}, \cite{LhaPri22a}.

\begin{figure}[h!]
$$\includegraphics[width=0.45\linewidth]{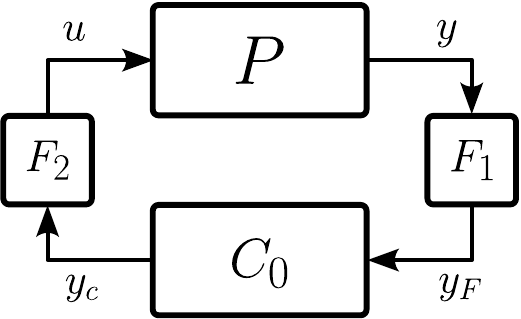}\vspace{-2mm}$$
\caption{Closed-loop of the plant and the controller. The controller consists of the input filter $F_2$, output filter $F_1$ and the finite-dimensional system $C_0$.}
\label{fig:FilterSystems}
\end{figure}

Among these references, the article \cite{Cur03} also addresses the problem of reducing the order of the finite-dimensional controllers. More specifically, it proposes an approach for developing reduced-order finite-dimensional robust output feedback controllers for stabilizing abstract parabolic PDEs with bounded control and observation operators. In this work, we generalize the results in \cite{Cur03} to abstract parabolic PDEs with possibly unbounded control and observation operators. Our approach is to introduce two finite-dimensional filters, one in the input channel and another in the output channel of the parabolic PDE, see Figure~\ref{fig:FilterSystems}. The filtered system, consisting of the input filter, the original PDE, and the output filter, has bounded control and observation operators. We apply the results in \cite{Cur03} to design a reduced-order controller which robustly stabilizes the filtered system, and then show that this controller along with the input and output filters also robustly stabilizes the original parabolic PDE. We explain this in greater detail below.

We consider a parabolic system of the form
\begin{subequations}
\label{eq:plantintro}
\eqn{
\dot{x}(t)&= Ax(t)+Bu(t), \qquad x(0)=x_0\in X\\
y(t)&= C x(t)
}
\end{subequations}
on a Hilbert space $X$.
Here $x(t)\in X$ is the state, $u(t)\in U$ is the input and $y(t)\in Y$ is the output, with $U$ and $Y$ being finite-dimensional spaces. The state operator $A$ is the generator of a semigroup on $X$ and is determined by a sesquilinear form on $V\times V$, where $V\subset X$. The control operator $B$ and the observation operator $C$ can be unbounded, and need not be admissible for the semigroup generated by $A$. The precise assumptions on $(A,B,C)$ are stated in Section \ref{sec:assmp}. Under the assumption that the unstable spectrum of $A$ consists of finitely many eigenvalues and the corresponding unstable eigenspace is controllable through $B$ and observable through $C$, our goal is to stabilize the system~\eqref{eq:plantintro} exponentially using a dynamic feedback controller of the form
\begin{subequations}
\label{eq:filtercontrintro}
\eqn{
\dot{y}_F(t)&= -\ggy y_F(t)+y(t), \qquad y_F(0)\in Y \label{eq:filtery}\\
\dot{x}_c(t) &= \Aci x_c(t)+\Bci y_F(t), \qquad x_c(0)\in X_c\\
\dot{u}(t)&=-\ggu u(t)+\Cci x_c(t)  + \Dci y_F(t), \qquad u(0)\in U \label{eq:filteru}
}
\end{subequations}
with $\ggu,\ggy>0$.
The controller consists of two filters and a finite-dimensional system \CONTRinner\ in a cascade configuration, see Figure \ref{fig:FilterSystems}.

We refer to the cascade interconnection of the input filter \eqref{eq:filteru}, the parabolic plant \eqref{eq:plantintro} and the output filter \eqref{eq:filtery}, with input $y_c$ and output $y_F$, as the \emph{filtered system}. The filtered system has bounded control and observation operators. Under our assumptions on $(A,B,C)$ we prove that the filtered system satisfies the conditions in \cite{Cur03}, which enables us to employ the algorithm in \cite{Cur03} to design a stabilizing reduced-order controller \CONTRinner\ for the filtered system. Naturally, the cascade interconnection of the input filter, this reduced-order controller  \CONTRinner\ and the output filter stabilizes the parabolic plant. In this approach to stabilizing the parabolic plant, the input and output filters play the crucial role of transforming the problem of stabilizing a plant with unbounded control and observation operators to a problem of stabilizing a plant with bounded control and observation operators. We remark that in \cite{WeiZha09} a similar concept has been explored in the context of well-posedness and controllability: The original infinite-dimensional system considered in  \cite{WeiZha09} may not be well-posed, but its cascade/coupled interconnection with a finite-dimensional system (filters) becomes well-posed.

The rest of the paper is organized as follows. We introduce the main assumptions about the parabolic plant \eqref{eq:plantintro} in Section \ref{sec:assmp}. The well-posedness of the closed-loop system consisting of the plant \eqref{eq:plantintro} and the controller \eqref{eq:filtercontrintro}, i.e. the closed-loop system in Figure \ref{fig:FilterSystems}, is established in Section \ref{sec:CLWellposedness}. We also show the exponential stabilisabilty and detectability of the filtered system in this section. In Section \ref{sec:ContrDesign} we address the problem of designing reduced-order stabilizing controllers for the plant. More specifically, in Section \ref{sec:RedOrd} we recall from \cite{Cur03} the reduced-order controller design algorithm for parabolic systems with bounded $B$ and $C$ operators, apply the algorithm to design controllers for parabolic systems with unbounded, but $V$-bounded, $B$ and $C$ operators in Section~\ref{sec:Case1}, and finally apply the algorithm to design controllers for parabolic systems with general unbounded $B$ and $C$ operators in Section~\ref{sec:Case2}. We illustrate our controller design using two examples, a 1D diffusion-reaction equation and a 2D reaction-convection-diffusion equation, in Section \ref{sec:PDEs}.

\textbf{Notation and terminology.}
If $X$ and $Y$ are Hilbert spaces and $A: \Dom(A)\subset X\to Y$ is a linear operator, we denote by $\Dom(A)$, $\ker(A)$, and $\ran(A)$ the domain, kernel, and range of $A$, respectively. The space of bounded linear operators from $X$ to $Y$ is denoted by
$\Lin(X,Y)$. If $A: \Dom(A)\subset X\to X$,  then $\gs(A)$ and $\rho(A)$ denote the spectrum and the resolvent set of $A$,
respectively. The inner product on $X$ is denoted by $\iprod{\cdot}{\cdot}$. When an operator $A: \Dom(A)\subset X\to X$ generates a strongly continuous semigroup on $X$, its domain $\Dom(A)$ is a Hilbert space when equipped with the norm defined by $\norm{x}^2_{A}=\norm{Ax}^2+\norm{x}^2$.
We denote $\Dom(A)$ by $X_1$, and denote by $X_{-1}$ the dual of $\Dom(A^\ast)$ with respect to the pivot space $X$~\cite[Sec.~2.10]{TuWe:09}. The operator $A$ can be extended to $X$ so that $A\in\Lscr(X,X_{-1})$ and $\lambda  - A$ is a bijection between $X$ and $X_{-1}$ for all $\lambda\in\cline$ with $\Re\lambda$ sufficiently large, see \citel{TuWe:09}{Sec. 2.10}.
We recall that a sesquilinear form $a(\cdot,\cdot):V\times V\to \C$ on a Hilbert space $V\subset X$ is \emph{bounded} if there exists $c_1>0$ such that
\eq{
\abs{a(\phi,\psi)}\le c_1 \norm{\phi}_V \norm{\psi}_V \qquad \forall \
 \phi,\psi\in V,
}
and it is \emph{weakly coercive} if there exist  $c_2,c_3>0$ such that
\eq{
\re a(\phi,\phi)\ge c_2 \norm{\phi}_V^2 - c_3\norm{\phi}_X^2 \qquad \forall \
 \phi\in V.
}
Let $\cline_-=\{s\in\cline\,\big|\, \Re s<0\}$ and $\cline_+=\{s\in\cline\,\big|\, \Re s>0\}$. The closure of $\cline^+$ in $\cline$ is denoted by $\overline{\cline^+}$.

\section{Main Assumptions} \label{sec:assmp}

In this section we pose our assumptions on the parameters of the system~\eqref{eq:plantintro} and the controller~\eqref{eq:filtercontrintro}.

\begin{assumption}
\label{ass:Aform}
Let $X$ and $V\subset X$ be Hilbert spaces such that $V$ is compactly embedded in $X$. We assume that $A$ is determined by a bounded and weakly coercive sesquilinear form $a(\cdot,\cdot):V\times V\to\C$ in the sense that
$$\Dom(A) =\setm{x\in V}{ \conj{a(x,\cdot)} \mbox{ has an extension to } \Lin(X,\C)}$$
 and $\iprod{-Ax}{\psi}=a(x,\psi)$ for all $x\in \Dom(A)$ and $\psi\in V$.
We assume further that $B\in \Lin(U,X_{-1})$ and $C: \Dom(C)\subset X\to Y$ for some finite-dimensional spaces $U$ and $Y$, and also that $X_1\subset \Dom(C)$, $C\vert_{X_1}\in \Lin(X_1,Y)$,  and $\ran((\gb-A)\inv B)\subset \Dom(C)$ for one/all $\gb\in\rho(A)$\footnote{In the terminology of the infinite-dimensional systems literature,
the \emph{observation operator} of our system is the restriction $C\vert_{X_1}$ of $C: \Dom(C)\subset X\to Y$ to the domain $X_1$ of $A$.}.
\end{assumption}

The assumption that $V$ is compactly embedded in $X$ can be relaxed and replaced with a milder assumption, see Remark~\ref{rm:Vnotcompact} for details.

Under Assumption~\ref{ass:Aform} there exists $\ga>0$ for which the operator $A-\ga$ generates an analytic semigroup on $X$, see~\citel{BanIto97}{Sec.~2} or~\citel{Are04}{Sec.~5.3.1}.
The transfer function of the system~\eqref{eq:plantintro} is given by $P(\gl)=C(\gl-A)\inv B$ for $\gl\in\rho(A)$.
Let $V^*$ denote the dual of $V$ with respect to the pivot space $X$~\citel{TuWe:09}{Sec. 2.9}. Identifying $X$ with its dual we have
\begin{equation} \label{eq:embed}
\Dscr(A^*)\hookrightarrow V\hookrightarrow X \hookrightarrow V^* \hookrightarrow X_{-1}.
\end{equation}
The operator $A$ can be extended to $V$ so that $A\in\Lscr(V,V^*)$,
\begin{equation} \label{eq:AextV}
 \iprod{-Ax}{\psi}_{V^*,V}=a(x,\psi) \FORALL x, \psi \in V
\end{equation}
and $\lambda  - A$ is a bijection between $V$ and $V^*$ for all $\lambda\in\cline$ with $\Re\lambda$ sufficiently large, see \citel{BanIto97}{Sec.~2}.
If we let $X_1^d$ be the Hilbert space $\Dom(A^\ast)$, we can define the dual operator $B^\ast\in \Lin(\Dom(A^\ast),U)$ of $B\in \Lin(X_{-1},U)$ by $\iprod{Bu}{x}_{X_{-1},X_1^d}=\iprod{u}{B^\ast x}_U$ for all $u\in U$ and $x\in X_1^d$.

The following assumption requires that  the unstable spectral subspace of the operator $A$ is finite-dimensional and that the corresponding ``unstable part'' of the system $(A,B,C)$ is controllable and observable. Details on spectral projections can be found in~\citel{CurZwa95book}{Lem.~2.5.7}.

\begin{assumption}
\label{ass:StabDetect}
Let Assumption~\textup{\ref{ass:Aform}} hold.
We assume that
 $\gs_+:=\gs(A)\cap \overline{\C_+}$ consists of a finite number of eigenvalues with finite algebraic multiplicities, and that $\gs_+$ and $\gs_-:=\gs(A)\cap \C_-$
 can be separated with a rectifiable, closed, simple curve which encloses containing $\gs_+$ in its interior.
Denote the spectral projection corresponding to $\gs_+$ by
 $P_+$ and define $A_+=AP_+\in \Lin(X_+)$,
$C_+=CP_+\in \Lin(X_+,Y)$, and
 $B_+=(B^\ast P_+^\ast)^\ast\in \Lin(U,X_+)$ (i.e., the dual operator of $B^\ast P_+^\ast\in \Lin(X_+^d,U)$ with $X_+^d=\ran(P_+^\ast)$).
We assume that
$(A_+,B_+,C_+)$ is controllable and observable.
\end{assumption}

\begin{remark}
\label{rem:Bplusform}
The unstable subsystem $(A_+,B_+,C_+)$ has an explicit form when
$A: \Dom(A)\subset X\to X$ has the form
\eq{
Ax &= \sum_{k\in \N}\gl_k \iprod{x}{\psi_k}\phi_k\\
\Dom(A)& = \setm{x\in X}{(\gl_k \iprod{x}{\psi_k})_k\in \ell^2(\C)},
}
where $(\gl_k)_{k\in\N}\subset \C$ is the sequence of eigenvalues of $A$ and $(\phi_k)_{k\in\N}\subset \Dom(A)$ and $(\psi_k)_{k\in\N}\subset \Dom(A^\ast)$ are biorthonormal sequences.
When the index set $I_+=\setm{k\in \N}{\re\gl_k\ge 0}$ is finite, it is straightforward to verify that
$X_+=\mathrm{span}\setm{\phi_k}{k\in I_+}$, and that for $x_+ =\sum_{k\in I_+}\ga_k\phi_k\in X_+$ and $u\in U$ we have
\eq{
A_+x_+ &= \sum_{k\in I_+}\gl_k \ga_k\phi_k, \qquad C_+x_+=\sum_{k\in I_+}\ga_+ C\phi_k\\
B_+u&= \sum_{k\in I_+}\iprod{u}{B^\ast \psi_k}\phi_k.
}
\end{remark}

The following assumption and definition introduce the  finite-dimensional Galerkin approximations $(A^n,B^n,C^n)$ of the system $(A,B,C)$ under certain conditions.

\begin{assumption}[Finite-Dimensional Approximating Subspaces]
\label{ass:Vnspaces}
We assume that there exists a sequence $(V^n)_{n\in\N}$ of finite-dimensional subspaces with
the ``$V$-approximation property'', i.e.,
for every $\phi\in V$ there exists a sequence $(\phi_n)_{n\in\N}$ such that $\phi_n\in V^n$ for all $n\in\N$ and  $\norm{\phi_n-\phi}_V\to 0$ as $n\to\infty$.
\end{assumption}

\begin{definition}[Galerkin Approximation]
\label{def:GalApprox}
If Assumptions~\ref{ass:Aform} and~\ref{ass:Vnspaces} hold and $B\in \Lin(U,X)$ and $C\in \Lin(X,Y)$ for some finite-dimensional spaces $U$ and $Y$, then the Galerkin approximation $(A^n,B^n,C^n)$ of $(A,B,C)$ on $V^n$ is a system with $A^n\in \Lin(V^n)$, $B^n\in \Lin(U,V^n)$, and $C^n\in \Lin(V^n,Y)$  defined by
\eq{
\iprod{-A^n\phi}{\psi}_X &= a(\phi,\psi), \qquad \phi,\psi\in V^n,\\
\iprod{B^n u}{\psi}_X &= \iprod{B u}{\psi}_X, \qquad u\in U,~\psi\in V^n,\\
\iprod{C^n \phi}{y}_Y &= \iprod{C \phi}{y}_Y, \qquad \phi\in V^n, ~y\in Y.
}
\end{definition}

As explained in Section~\ref{sec:intro}, the controller~\eqref{eq:filtercontrintro} consists of the filters and the finite-dimensional linear system $(a_c,b_c,c_c,d_c)$.
Our general approach is also applicable for more general filters with zero feedthrough terms, but for simplicity we restrict our attention to the particular filters~\eqref{eq:filtery} and~\eqref{eq:filteru} with $\gg_1,\gg_2>0$.

\section{Well-Posedness of the Closed-Loop System}
\label{sec:CLWellposedness}

The closed-loop system
consisting of~\eqref{eq:plantintro} and~\eqref{eq:filtercontrintro}
with state $x_{cl}(t)=(y_F(t),x(t),u(t),x_c(t))$
can be recast as an abstract Cauchy problem
\eq{
\dot x_{cl}(t)&=\Acl x_{cl}(t), \qquad x_{cl}(0)\in X_{cl}
}
on the state space $\Xcl = Y\times X\times U\times X_c$
 with
\eq{
\Acl  &=  \pmat{-\ggy&C&0&0\\0&A&B&0\\\Dci&0&-\ggu&\Cci\\\Bci&0&0&\Aci},
\\
\Dom(\Acl) &=  \setm{(y_F,x,u,x_c)\in \Xcl }{Ax+Bu\in X}.
}

The following result shows that the closed-loop system is well-posed in the sense that $\Acl$ generates a strongly continuous semigroup.

\begin{theorem}
\label{thm:CLWellposedness}
Suppose that Assumption~\textup{\ref{ass:Aform}} holds and that $\gg_1,\gg_2>0$.
Then there exists $\ga>0$ such that the operator $\Acl-\ga$ generates an analytic semigroup on $\Xcl$.
\end{theorem}

To prove Theorem~\ref{thm:CLWellposedness},  we first define $X_F = Y\times X\times U$ and the operators $(A_F,B_F,C_F)$
such that
\begin{subequations}\label{eq:AFformula}
\eqn{
A_F &= \pmat{-\ggy&C&0\\0&A&B\\0&0&-\ggu}, \qquad B_F = \pmat{0\\0\\I}\\
\Dom(A_F)&=  \setm{(y_F,x,u)\in X_F}{Ax+Bu\in X},
}
\end{subequations}
and $C_F=\pmat{I,\,0,\,0}$.
The operator $\Acl$ has the form
\eqn{
\label{eq:Aclstructure}
\Acl = \pmat{A_F+B_F\Dci C_F&B_F\Cci\\\Bci C_F&\Aci},
\qquad \Dom(\Acl) = \Dom(A_F)\times X_c.
}
In order to show that $\Acl$ generates a semigroup we will introduce a state transformation
 for the system \PLANTfilter. We will later use this same transformation in our stabilizing controller design.
For a fixed $\gb\in \rho(A)$ we define $B_\gb = (\gb-A)\inv B\in \Lin(U,X)$ and $C_\gb = C(\gb-A)\inv\in \Lin(X,Y)$, and
define
$Q_\gb\in \Lin(X_F)$ by
\eqn{
\label{eq:Qdef}
Q_\gb
&=\pmat{I&C_\gb& P(\gb)(\gb+\ggu)\inv\\0&I&-B_\gb\\0&0&I}
}
with inverse $Q_\gb\inv\in \Lin(X_F)$ given by
\eq{
Q_\gb\inv
 &=
\pmat{I&-C_\gb&-C_\gb B_\gb - P(\gb)(\gb+\ggu)\inv\\0&I&B_\gb \\0&0&I}.
}
We then define the transformed system \PLANTtransformed\ with the operators $A_T=Q_\gb A_FQ_\gb\inv$ with domain $\Dom(A_T)=Q_\gb \Dom(A_F)$,  $B_T=Q_\gb B_F$, and $C_T=C_FQ_\gb\inv$.

\begin{lemma}
\label{lem:ATsys}
Suppose that Assumption~\textup{\ref{ass:Aform}} holds and $\gg_1,\gg_2>0$.
The operators of the system \PLANTtransformed\ have the forms
\eq{
A_T &=
\pmat{-\ggy&(\gb+\gg_1) C_\gb&P_{\gb,\gg_1,\gg_2}
 \\0&A&B_\gb(\gb+\ggu)\\0&0&-\ggu}, \quad
B_T= \pmat{P(\gb)(\gb+\ggu)\inv\\-B_\gb\\I},\\
C_T&=\pmat{I,\,-C_\gb,\, -C_\gb B_\gb - P(\gb)(\gb+\ggu)\inv},
}
with $\Dom(A_T)=Y\times \Dom(A)\times U$ and $P_{\gb,\gg_1,\gg_2}=
(\gb+\gg_1) (C_\gb B_\gb +P(\gb)(\gb+\ggu)\inv)$.
\end{lemma}

\begin{proof}
It is straightforward to verify that under Assumption~\ref{ass:Aform} the operator $S: \Dom(S)\subset X\times U\to X\times Y$ defined by
\eq{
 S=\pmat{A&B\\C&0},
\qquad \Dom(S) = \setm{(x,u)\in X\times U}{Ax+Bu\in X}
}
is a system node in the sense of~\citel{Sta05book}{Def.~4.7.2}.
We have from~\citel{Sta05book}{Lem.~4.7.18(ii)} that the operator $\pmatsmall{I&B_\gb\\0&I}\in \Lin(X\times U)$ maps $\Dom(A)\times U$ one-to-one and onto
$\Dom(S)$,
 and that
\eq{
\pmat{C&0\\A&B}\pmat{I&B_\gb\\0&I}
=
\pmat{C&P(\gb)\\A&\gb B_\gb} : \Dom(A)\times U\subset X\times U\to Y\times X.
}
This and the structure of $Q_\gb$ imply that $\Dom(A_T)=Y\times \Dom(A)\times U$. A straightforward computation using
\ieq{
\gg_1 C_\gb x +Cx +C_\gb Ax
= (\gb+\gg_1) C_\gb x
}
for all $x\in \Dom(A)$
shows that $A_T=Q_\gb A_F Q_\gb\inv$ has the form in the claim.
The expressions for $B_T$ and $C_T$  follow by direct computations from the formulas $B_T=Q_\gb B_F$ and  $C_T=C_FQ_\gb\inv $.
\end{proof}

\begin{proof}[Proof of Theorem~\textup{\ref{thm:CLWellposedness}}]
Since
 $A-\ga_1$ generates an analytic semigroup
for some $\ga_1>0$,
the formula for $A_T=Q_\gb A_F Q_\gb\inv$ in Lemma~\ref{lem:ATsys} together with~\citel{EngNag00book}{Thm.~III.2.10} implies that
 $A_T-\ga_2$ generates an analytic semigroup for some $\ga_2>0$.
By similarity, also $A_F-\ga_2$ generates an analytic semigroup.
Since $B_F\in \Lin(U,X_F)$ and $C_F\in \Lin(X_F,Y)$, and since $X_c$ is finite-dimensional, \citel{EngNag00book}{Thm.~III.2.10} implies that there exists $\ga>0$ such that
 $\Acl-\ga$ generates an analytic semigroup  on $\Xcl$.
\end{proof}

\begin{remark}
\label{rem:AFATsg}
The arguments in the proof of Theorem~\ref{thm:CLWellposedness} show that the operators $A_F$ and $A_T$ generate strongly continuous semigroups on $X_F$.
\end{remark}

\begin{remark}
\label{rem:CLWPaltproof}
The transformation $Q_\gb$ is closely related to the ``Fattorini technique'' for reformulating systems with smooth boundary as distributed parameter systems with bounded input operators~\cite{Fat68a,Zwa17}. Indeed, the part of the similarity transformation $Q_\gb$ which modifies the input operator of \PLANT\ coincides with the transformation in this argument.
The remaining part of $Q_\gb$ introduces an analogous transformation for the output of \PLANT.
\end{remark}

\begin{lemma}
\label{lem:FSysStabDetect}
Suppose that Assumptions~\textup{\ref{ass:Aform}} and~\textup{\ref{ass:StabDetect}} hold.
The system \PLANTfilter\ is exponentially stabilisable and detectable, i.e.,
there exist $K\in \Lin(X_F,U)$ and $L\in \Lin(Y,X_F)$ such that the semigroups generated by $A_F+B_FK $ and $A_F+LC_F$ are exponentially stable.
\end{lemma}

\begin{proof}
To facilitate the use of a duality argument for showing stabilisability, we complete the proof of the detectability for a slightly more general
operator
 $A_F: \Dom(A_F)\subset X_F\to X_F$. More precisely, we assume that
\begin{subequations}
\label{eq:AFsysnode}
\eqn{
A_F &= \pmat{-\ggy&C\&D\\0&A\&B\\0&(0,-\ggu)},
\\
\Dom(A_F)&=  \setm{(y_F,x,u)\in X_F}{\pmatsmall{x\\u}\in \Dom(S)},
}
\end{subequations}
where $S=\pmatsmall{A\&B \\ C\&D}: \Dom(S)\to X\times U\to X\times Y$
is a system node in the sense of~\citel{Sta05book}{Def.~4.7.2}.
Here we assume that the main operator $A$ and the observation operator $C_0$ of $S$, defined by $Ax=A\&B \pmatsmall{x\\0}$ and $C_0x=C\&D \pmatsmall{x\\0}$ for $x\in \Dom(A)=\setm{x\in X}{\pmatsmall{x\\0}\in \Dom(S)}$, have
 the properties in
Assumptions~\textup{\ref{ass:Aform}} and~\textup{\ref{ass:StabDetect}}. In particular, we assume that  the spectral projection $P_+$ of $A$ has finite rank and if we define
 $A_+=AP_+$ and $C_+=C_0P_+$, then
$(C_+,A_+)$ is observable.
Finally, we assume that $A_F$ in \eqref{eq:AFsysnode} generates a semigroup on $X_F$ (which is valid for our $A_F$ in \eqref{eq:AFformula} by Remark \ref{rem:AFATsg}).

By~\citel{CurZwa95book}{Lem.~2.5.7} we can use the
spectral projection $P_+$ to decompose $X$ into $X=X_+\oplus X_-$, where $X_+=\ran(P_+)$ and $X_-=\ran(I-P_+)$. The spaces $X_+$ and $X_-$ are invariant subspaces of $A$, and therefore $A$ has the form $A=\diagonal(A_+,A_-)$, where $A_+\in \Lin(X_+)$ and $A_-: \Dom(A_-)\subset X_-\to X_-$ with $\Dom(A_-)=\Dom(A)\cap X_-$~\citel{CurZwa95book}{Lem.~2.5.7}.

We will show that $\ker(\gl-A_F)\cap \ker(C_F)=\set{0}$ for all $\gl\in \gs(A_F)\cap \overline{\C_+}$, which will imply that $(C_F,A_F)$ is exponentially detectable by~\citel{CurZwa95book}{Thm.~5.2.11}.
To this end,
let
$\gl\in \gs_+=\gs(A_F)\cap \overline{\C_+}$ and
 $(y_F,x,u)\in \ker(\gl-A_F)\cap \ker(C_F)$ be arbitrary.
Since $C_F=[I,0,0]$, we have $y_F=0$.
Moreover, the structure of $A_F$ and $\gg_2>0$ imply that $u=0$. Since $(y_F,x,u)\in \Dom(A_F)$ by assumption, we also have that $x\in \Dom(A)$. Denoting
$x_+=P_+x\in \Dom(A)$ and $x_-=(I-P_+)x\in \Dom(A)$, the identity $(\gl-A_F)(0,x,0)=0$ implies that
\eq{
0=\pmat{-C_0\\\gl-A} x
=\pmat{-C_+&-C_0\\\gl-A_+&0\\0&\gl-A_-} \pmat{x_+\\x_-}.
}
Since $\gl\in \rho(A_-)$, we must have $x_-=0$.
Thus
$x_+\in \ker(\gl-A_+)\cap \ker(C_+)=\set{0}$, where the triviality of the intersection follows from the observability of $(C_+,A_+)$.
This completes the proof that $(y_F,x,u)=0$.
Since $\gl\in \gs_+$ and $(y_F,x,u)\in \ker(\gl-A_F)\cap \ker(C_F)$ were arbitrary,
$(C_F,A_F)$ is detectable by~\citel{CurZwa95book}{Thm.~5.2.11}.

Assume now that $(A_+,B_+)$ is controllable.
If we define $Q=\pmatsmall{0&0&I\\0&I&0\\I&0&0}\in \Lin(U\times X\times Y,Y\times X\times U)$, then~\citel{Sta05book}{Lem.~6.2.14} shows that the adjoint
 $A_F^\ast :\Dom(A_F^\ast)\subset X_F\to X_F$ of $A_F$ satisfies
\eq{
Q\inv A_F^\ast Q
= \pmat{-\ggu&[C\&D]^d\\0&[A\&B]^d\\0&(0,-\ggy)},
}
where $S^\ast=\pmatsmall{[A\&B]^d\\ [C\&D]^d}$ is the dual of the system node  $S$. By~\citel{Sta05book}{Lem.~6.2.14} we also have that the main operator of $S^\ast $ is given by $A^d = A^\ast$, and its
 observation operator is $C_0^d=B^\ast$.
In particular, $C_0^dP_+^\ast=[C\&D]^d\pmatsmall{P_+^\ast\\0} = B^\ast P_+^\ast$, and thus the pair $(C_0^dP_+^\ast,A^d P_+^\ast)$ is observable by Assumption~\ref{ass:StabDetect}.
Since $A_F$ is a generator of a semigroup on $X_F$, the same is true for $Q\inv A_F^\ast Q$.
 The analogous structures of the pairs $(C_F,A_F)$ and $(B_F^\ast Q\inv,QA_F^\ast Q\inv)$
and the argument in the first part of the proof show that $(B_F^\ast,A_F^\ast)$ is exponentially detectable,
 and thus $(A_F,B_F)$ is exponentially stabilisable.
\end{proof}

\begin{remark}
The same arguments as in Theorem~\ref{thm:CLWellposedness} and Lemma~\ref{lem:ATsys} can be used to show that if $A_F$ is defined as in~\eqref{eq:AFsysnode} and $A-\ga_1$ generates an analytic semigroup for some $\ga_1\in\R$, then
 $A_F-\ga$
 generates an analytic semigroup on $X_F$ for some $\ga\in\R$.
In these arguments  $B\in \Lin(U,X_{-1})$ is the control operator of $S$~\citel{Sta05book}{Def.~4.7.4} which satisfies $A\&B \pmatsmall{x\\u}=Ax+Bu$ for all $(x,u)\in \Dom(S)$.
Moreover,
$C_\gb$ is redefined as $C_0(\gb-A)\inv\in \Lin(X,Y)$, and $P(\gl)$ is the transfer function of the system node $S$ defined by $P(\gl)=C\&D \pmatsmall{(\gl-A)\inv B\\I}$ for $\gl\in \rho(A)$~\citel{Sta05book}{Def.~4.7.4}.
\end{remark}

\section{Finite-Dimensional Controller Design}
\label{sec:ContrDesign}

Recall the spaces $X$, $V$, $V^n$, $U$ and $Y$, the operators $A$, $B$ and $C$, and the bounded weakly coercive sesquilinear form $a(\cdot,\cdot)$ introduced in Section \ref{sec:assmp}. In this section, our goal is to design finite-dimensional stabilizing controllers of the form \eqref{eq:filtercontrintro} for the infinite-dimensional system \eqref{eq:plantintro}.
By this we mean choosing the parameters $\ggy,\ggu>0$ and \CONTRinner\ in such a way that the semigroup generated by the state operator $\Acl$ of the closed-loop system is exponentially stable. We address this objective in
 Sections \ref{sec:Case1} and \ref{sec:Case2}. In Section~\ref{sec:Case1} we stabilise systems whose input and output operators have an additional relative boundedness property, namely, $B\in \Lin(U,V^\ast)$ and $C\in \Lin(V,Y)$. The general case of systems satisfying Assumption~\ref{ass:Aform} is covered in Section~\ref{sec:Case2}.
In both cases the design process is based on the
reduced-order stabilising controller design in~\cite{Cur03} for systems with \emph{bounded} operators $B$ and $C$, and we recall this design algorithm in Section~\ref{sec:RedOrd}.

\subsection{Reduced-order controller design for bounded input and output operators} \label{sec:RedOrd}

In this section we present the algorithm from \cite{Cur03} for designing reduced-order controllers for infinite-dimensional systems with bounded control and observation operators.
Accordingly, suppose that $B$ and $C$ are bounded operators, i.e.,
\begin{equation} \label{eq:BCbounded}
  B\in\Lscr(U,X), \qquad C\in\Lscr(X,Y).
\end{equation}
Let $(A^n,B^n,C^n)$ be the Galerkin approximations of $(A,B,C)$ in Definition~\ref{def:GalApprox}.
The following algorithm for designing a stabilizing reduced-order controller of dimension $r<n$ for \eqref{eq:plantintro} was been presented in \cite[Sec.~4.5.1]{Cur03}.  \vspace{3mm}

\hrule\hrule\hrule\vspace{1mm}
Reducer-order controller design algorithm\footnote{In this algorithm  $A^n$, $B^n$ and $C^n$ must be regarded as complex-valued matrices of appropriate dimensions obtained by choosing a basis for $V^n$. } \vspace{1mm}
\hrule\hrule\hrule
\vspace{2mm}
{\small
\begin{enumerate}[leftmargin=2cm, label={\textbf{Step \arabic*\!\! :}}]
 \item Fix $n$ and $r$ sufficiently large with $r<n$.
 \item Find an $r^{\rm th}$-order LQG-balanced truncation of $(A^n,B^n,C^n)$ as follows:
 \begin{enumerate}[label={\textbf{Step 2\alph*\!\! :}}]
  \item Solve the following Riccati equations for nonnegative $P^n$ and $Q^n$:
     \begin{align*}
      & A^n P^n + P^n (A^n)^* - P^n (C^n)^* C^n P^n + B^n (B^n)^* = 0, \\
      & (A^n)^* Q^n + Q^n A^n - Q^n B^n (B^n)^* Q^n + (C^n)^* C^n = 0.
     \end{align*}
  \item Find $R^n$ and $L^n$ such that $P^n = R^n (R^n)^*$, $Q^n = L^n (L^n)^*$.
  \item Let $(L^n)^* R^n=M\Sigma N^*$ be the singular value decomposition of $(L^n)^* R^n$.
  \item Let $T_1$ be the first $r$ columns of $R^n_r N \Sigma^{-\frac{1}{2}}$ and $T_2$ be the first $r$ rows of $\Sigma^{-\frac{1}{2}}M^*(L^n_r)^*$. The $r^{\rm th}$-order LQG-balanced truncation of $(A^n,B^n,C^n)$ is $(A^n(r),B^n(r),C^n(r))$ with $A^n(r)= T_2 A^n T_1$, $B^n(r)= T_2 B^n$ and $C^n(r)= C^n T_1$.
 \end{enumerate}
 \item Let $\lambda_{n,1} \geq \lambda_{n,2} \geq \cdots \lambda_{n,n}$ be the eigenvalues of $P^n Q^n$. Fix $0<\eps<1/\sqrt{1+\lambda_{n,1}}$  and define
     $$ K^n(r) = -(B^n(r))^* \diagonal\big(\sqrt{\lambda_{n,k}}\big)_{k=1}^r,$$
     $$ H^n_\eps(r) = - \diagonal\left(\frac{\sqrt{\lambda_{n,k}}} {1-\eps^2-\eps^2 \lambda_{n,k}} \right)_{k=1}^r (C_n(r))^*. $$
     Then the state-space matrices $(A_c(n,r),B_c(n,r),C_c(n,r),D_c(n,r))$ for the desired finite-dimensional controller are
     \begin{equation} \label{eq:redcontroller}
     \big(A^n(r) + B^n(r) K^n(r) + H^n_\eps(r) C^n(r), \ -H^n_\eps(r),  \ K^n(r), \ 0\big).
     \end{equation}
\end{enumerate}
}
\vspace{1mm}
\hrule\hrule\hrule
\vspace{5mm}

In the following theorem we briefly verify that the assumptions in \cite[Thm. 4.12]{Cur03} hold so that the above algorithm indeed yields a robust stabilizing controller for \eqref{eq:plantintro} for bounded $B$ and $C$.

\begin{theorem}
\label{thm:RobContrBackgroundThm}
Suppose that $(A,B,C)$ and $(V^n)_{n\in\N}$ satisfy Assumptions \textup{\ref{ass:Aform}} 
and \textup{\ref{ass:Vnspaces}}, $B\in \Lscr(U,X)$, $C\in \Lscr(X,Y)$ and $(A,B,C)$ is exponentially stabilisable and detectable. Let $(A^n,B^n,C^n)$ be the Galerkin approximation of $(A,B,C)$ with respect to $V^n$. Then for all $n,r\in \N$ sufficiently large with $r<n$, the controller determined by the matrices in \eqref{eq:redcontroller} stabilizes the plant \eqref{eq:plantintro} exponentially and, furthermore, there exists a $\mu>0$ independent of $n,r$ such that the controller also stabilizes \eqref{eq:plantintro} with $(A+\delta A, B+\delta B, C + \delta C)$ in place of $(A,B,C)$ exponentially provided that
$$ \|\delta A\|_{\Lscr(X)}<\mu, \quad \|\delta B\|_{\Lscr(U,X)}<\mu, \quad \|\delta C\|_{\Lscr(X,Y)}<\mu.$$
\end{theorem}
\begin{proof}
The claims in this theorem follow directly from the results in \cite{BanIto88}, \cite{BanKun84} and \cite{Cur03}. We provide a brief sketch of the proof below.
The spaces $(V^n)_{n\in\nline}$ and the finite-dimensional approximations $(A^n,B^n,C^n)$ for $n\in\nline$ satisfy the four conditions (A1)-(A4) in~\citel{Cur03}{Thm.~4.10}. More precisely, Condition (A1) in~\citel{Cur03}{Thm.~4.10} follows directly from the $V$-approximation property in Assumption \ref{ass:Vnspaces} and the definitions of $B^n$ and $C^n$. Condition (A2) follows from \citel{BanIto88}{Thm.~2.3} applied to $A$ and its adjoint $A^\ast$, which is determined by the bounded and weakly coercive sesquilinear form $a^\ast(\cdot,\cdot): V\times V\to \C$ defined by $a^\ast (\phi,\psi)=\conj{a(\psi,\phi)}$ for all $\phi,\psi\in V$. Finally, since $V$ is compactly embedded in $X$, Conditions (A3) and (A4) can be established for all $n$ sufficiently large by mimicking the proof of \cite[Lem. 3.3]{BanKun84} for the pairs $(A^n,B^n)$ and $((A^n)^*,(C^n)^*)$, respectively. With this all the assumptions of \cite[Thm. 4.12]{Cur03} hold and the claims in the statement of this theorem follow directly from \cite[Thm. 4.12]{Cur03}.
\end{proof}

\begin{remark} \label{rm:Vnotcompact}
In the proof of \cite[Lem. 3.3]{BanKun84}, which we rely on to establish Theorem \ref{thm:RobContrBackgroundThm}, the following result is shown: Let $K\in \Lscr(X,U)$ be such that $A+BK$ is exponentially stable and let $A^n_K=A^n+\Pi^n BK$ for $n\in N$. Here $\Pi^n: X\to V^n$ is the orthogonal projection. Suppose that $(n_k)_{k\in\N}$ is an increasing sequence of positive integers and $(\lambda_{n_k})_{k\in\N}$ is a bounded sequence of scalars with $\lambda_{n_k}$ being an eigenvalue of $A^{n_k}_K$. Then any limit point $\lambda$ of the sequence $(\lambda_{n_k})_{k\in\N}$ is an eigenvalue of $A+BK$. This is crucial result in the proof of \cite[Lem. 3.3]{BanKun84} and it relies on $V$ being compactly embedded in $X$ ($V=H^1_0(\Omega)$ and $X=L^2(\Omega)$ in \cite{BanKun84}). The compact embedding of $V$ in $X$ is not needed anywhere else in the proof of \cite[Lem. 3.3]{BanKun84} or, for that matter, in this paper. For certain parabolic systems of the form \eqref{eq:plantintro}, $V$ is not compactly embedded in $X$, but the above result holds. For instance, in \cite[Prop. 4.2]{Heatmemory} a general form of the above result is established for a heat-memory system with bounded $B$ operator, see also \cite[Remark 4.4]{Heatmemory} which discusses the compact embedding issue in detail. The results in this work can be applied to such systems to obtain reduced-order stabilizing controllers.
\end{remark}

In the next remark, we recall from \cite{Cur03} certain robustness properties of the reduced-order controller presented in this section and then discuss its implications.

\begin{remark} \label{rem:robustness}
Let $(A,B,C)$ be as in Theorem \ref{thm:RobContrBackgroundThm}. The largest eigenvalue $\lambda_{n,1}$ of $P^n Q^n$ (see Step 3 of the algorithm) converges to the largest eigenvalue $\lambda_1$ of $P Q$ as $n\to\infty$, where $P$ and $Q$ are the unique nonnegative solutions of the Riccati equations
\begin{align}
 & A P + P A^* - P C^* C P + B B^* = 0, \label{eq:APRiccati}\\
 & A^* Q + Q A - Q B B^* Q + C^* C = 0. \label{eq:AQRiccati}
\end{align}
The robustness margin $\mu$ in  Theorem \ref{thm:RobContrBackgroundThm} is determined by $\lambda_1$. More specifically, the reduced-order controller is robust to left-coprime factor perturbations of size less than  $1/\sqrt{1+\lambda_{n,1}}$, which is close to $1/\sqrt{1+\lambda_1}$ for large $n$, see \citel{Cur03}{Thm.~4.12}. So the robustness margin $\mu$ in  Theorem \ref{thm:RobContrBackgroundThm} is proportional to $1/\sqrt{1+\lambda_1}$ for large $n$.

Consider a family of operators $(A_\alpha,B_\alpha,C_\alpha)$ with $\alpha\in(0,1]$ which satisfy the conditions on $(A,B,C)$ in Theorem \ref{thm:RobContrBackgroundThm}. Assume that $A_\alpha= A +\Delta A_\alpha$ with $\Delta A_\alpha \in \Lscr(X)$ and
\begin{equation} \label{eq:alphalimits}
 \lim_{\alpha\downarrow 0}\|\Delta A_\alpha\|_{\Lscr(X)}= \lim_{\alpha\downarrow 0}\|B-B_\alpha\|_{\Lscr(U,X)}= \lim_{\alpha\downarrow 0}\|C-C_\alpha\|_{\Lscr(X,Y)}=0.
\end{equation}
Let $P_\alpha$ and $Q_\alpha$ be the solutions of \eqref{eq:APRiccati}--\eqref{eq:AQRiccati} with $(A_\alpha,B_\alpha,C_\alpha)$ in place of $(A,B,C)$ and let $\lambda_{1,\alpha}$ be the largest eigenvalue of $P_\alpha Q_\alpha$. Since \eqref{eq:alphalimits} holds, $P_\alpha$ and $Q_\alpha$ converge to $P$ and $Q$ in the operator norm as $\alpha\to0$. Combining this with the observations that $PQ$ and $P_\alpha Q_\alpha$ are compact operators ~\citel{CurZwa95book}{Cor.~9.4.11} and the largest eigenvalues of $P^{1/2}QP^{1/2}$ and $P_\alpha^{1/2}Q_\alpha P_\alpha^{1/2}$ are $\lambda_1$ and $\lambda_{1,\alpha}$, respectively, it follows via the min-max principle that $\lambda_{1,\alpha}$ converges to $\lambda_1$ as $\alpha\to0$. Suppose that a reduced-order controller is designed for $(A_\alpha,B_\alpha,C_\alpha)$, then its robustness margin $\mu_\alpha$ (corresponding to $\mu$ in Theorem \ref{thm:RobContrBackgroundThm}) is proportional to $1/\sqrt{1+\lambda_{1,\alpha}}$ which is close to $1/\sqrt{1+\lambda_1}$ for $\alpha$ sufficiently small. Since \eqref{eq:alphalimits} holds, this controller will robustly stabilize \eqref{eq:plantintro} provided $\alpha$ is sufficiently small. In other words, a reduced-order controller designed for $(A_\alpha,B_\alpha,C_\alpha)$ with $\alpha$ sufficiently small and $n,r$ sufficiently large with $n>r$ will robustly stabilize \eqref{eq:plantintro}.
\end{remark}

\subsection{Controller design for $V$-bounded input and output operators}
\label{sec:Case1}

In this section, we assume that $B$ and $C$ are $V$-bounded operators, i.e.,
\begin{equation} \label{eq:BCVbounded}
  B\in\Lscr(U,V^*), \qquad C\in\Lscr(V,Y).
\end{equation}
So we have $B^*\in\Lscr(V,U)$. Since $B$ and $C$ may be unbounded,
the reduced-order controller design algorithm in Section~\ref{sec:RedOrd} cannot be applied directly to $(A^n,B^n,C^n)$ to obtain a stabilizing controller for the plant \eqref{eq:plantintro}. Instead, we utilise the controller structure in~\eqref{eq:filtercontrintro} with the two filters. More specifically, we design the part $(a_c,b_c,c_c,d_c)$ in ~\eqref{eq:filtercontrintro} as a finite-dimensional reduced-order controller for the filtered system $(A_F,B_F,C_F)$, which consists of $(A,B,C)$ in cascade with the filters, and then show that ~\eqref{eq:filtercontrintro} with the obtained $(a_c,b_c,c_c,d_c)$ stabilizes \eqref{eq:plantintro}. The details are presented below.

Consider the bounded sesquilinear form $b(\cdot,\cdot): U\times V\to \C$ defined by
$$ b(u,\psi)=\langle u, B^*\psi\rangle_U \FORALL u\in U,\, \psi\in V. $$
Using \eqref{eq:AextV}, we get
\begin{equation} \label{eq:aplusb}
 a(\phi,\psi) - b(u,\psi) = -\iprod{A\phi+Bu}{\psi}_{V^\ast,V} \FORALL \phi,\psi\in V, \ u\in U.
\end{equation}
Define $B^n\in \Lin(U,V^n)$ so that $\iprod{B^n u}{\psi} = b(u,\psi)$ for all $ u\in U$ and $\psi\in V^n$ and define
$C^n=C\vert_{V^n}\in \Lin(V^n,Y)$. Recall that $X_F=Y \times X \times U$ and let  the operators $A_F$, $B_F$ and $C_F$ be defined as in Section~\ref{sec:CLWellposedness}. Denote $V_F^n=Y\times V^n\times U$ and define
$A_F^n\in \Lin(V_F^n)$, $B_F^n\in \Lin(U,V_F^n)$, and $C_F^n\in \Lin(V_F^n,Y)$ by
\eqn{
\label{eq:AFnBFnCFn}
A_F^n = \pmat{-\ggy&C^n&0\\0&A^n&B^n\\0&0&-\ggu},
\quad B_F^n = \pmat{0\\0\\I}
, \quad
C_F^n = \pmat{I,\, 0,\, 0}.
}

Our first main result below shows that a parabolic system~\eqref{eq:plantintro} with $V$-bounded input and output operators can be stabilised with a finite-dimensional reduced-order controller of the form~\eqref{eq:filtercontrintro}.

\begin{theorem}
\label{thm:StabContrMild}
Suppose that the operators $(A,B,C)$ and the spaces $(V^n)_{n\in\nline}$ satisfy Assumptions \textup{\ref{ass:Aform}}, \textup{\ref{ass:StabDetect}} and \textup{\ref{ass:Vnspaces}} with $B\in \Lin(U,V^\ast)$ and $C\in \Lin(V,Y)$. Fix $\ggy,\ggu>0$. Then for all $n,r\in \N$ sufficiently large with $r<n$, the controller in \eqref{eq:filtercontrintro} with $(a_c,b_c,c_c,d_c)$ being the matrices
$$(A_c(n,r),B_c(n,r),C_c(n,r),D_c(n,r))$$
obtained by applying the reduced-order controller design algorithm to $(A_F^n,B_F^n,$ $C_F^n)$ stabilizes the plant \eqref{eq:plantintro} exponentially. Furthermore, there exists a $\mu>0$ independent of $n,r$ such that the same controller exponentially stabilizes \eqref{eq:plantintro} with $(A+\delta A, B+\delta B, C + \delta C)$ in place of $(A,B,C)$ provided that
$$ \|\delta A\|_{\Lscr(X)}<\mu, \quad \|\delta B\|_{\Lscr(U,X)}<\mu, \quad \|\delta C\|_{\Lscr(X,Y)}<\mu.$$
\end{theorem}

\begin{proof}
We complete the proof of this theorem in 3 steps. In Step 1 we show that $A_F$ is determined by a bounded, weakly coercive sesquilinear form $a_F(\cdot,\cdot):V_F\times V_F\to \C$, where $V_F=Y \times V \times U$. We then show in Step 2 that $(V_F^n)_{n\in\nline}$ has the $V_F$-approximation property and $(A_F^n,B_F^n,C_F^n)$ is the Galerkin approximation of $(A_F,B_F,C_F)$ on $V_F^n$. Finally, in Step 3 we appeal to Theorem \ref{thm:RobContrBackgroundThm} and conclude that the controller~\eqref{eq:filtercontrintro} designed as discussed in the theorem statement above stabilizes the plant~\eqref{eq:plantintro} and that the claim regarding the robustness of the stabilisation holds.

\noindent
{\bf Step 1.} Consider the sesquilinear form  $a_F(\cdot,\cdot):V_F\times V_F\to \C$ defined by
$$a_F(\phi_F,\psi_F) = \gg_1 \iprod{y_1}{y_2}_Y- \iprod{C\phi}{y_2}_Y
+ a(\phi,\psi)-b(u_1,\psi) + \gg_2\iprod{u_1}{u_2}_U$$
for $\phi_F=(y_1,\phi,u_1)\in V_F$, $\psi_F=(y_2,\psi,u_2)\in V_F$. The boundedness of $a_F$ follows easily from the boundedness of $a(\cdot,\cdot): V\times V\to \C$ and $b(\cdot,\cdot):U\times V\to \C$ and the estimate $\abs{\iprod{C\phi}{y}_Y}\leq \norm{C}_{\Lin(V,Y)}\norm{\phi}_V\norm{y}_Y$ for $\phi\in V$ and $y\in Y$. Recall that $a(\cdot,\cdot):V \times V\to \C$ is weakly coercive. Let $c_a,c_b,c_c,\gl_0>0$ be such that $\re a(\phi,\phi)+ \gl_0\norm{\phi}_X^2\geq c_a\norm{\phi}_V^2$,  $\abs{b(u,\psi)}\leq c_b \norm{u}_U \norm{\phi}_V$ and $\abs{\iprod{C\phi}{y}_Y}\leq c_c \norm{\phi}_V \norm{y}_Y$ for all $u\in U$, $y\in Y$, and $\phi\in V$.
Then for all $\phi_F=(y,\phi,u)\in V_F$ we have
\begin{align*}
 \re a_F (\phi_F,\phi_F) &= \gg_1 \norm{y}_Y^2- \re\iprod{C\phi}{y}_Y
 + \re a(\phi,\phi)- \re b(u,\phi) + \gg_2\norm{u}_U^2\\
 &\geq \gg_1 \norm{y}_Y^2- c_c\norm{\phi}_V\norm{y}_Y
 + c_a \norm{\phi}_V^2 - \gl_0 \norm{\phi}_X^2 \\
 &\quad - c_b \norm{u}_U\norm{\phi}_V + \gg_2\norm{u}_U^2.
\end{align*}
Since $\norm{\phi_F}_{X_F}^2=\norm{y}_Y^2+\norm{\phi}_X^2+\norm{u}_U^2$ and $\norm{\phi_F}_{V_F}^2=\norm{y}_Y^2+\norm{\phi}_V^2+\norm{u}_U^2$, the above estimate together with the Young's inequality ($ab\leq \epsilon a^2+b^2/\epsilon$ for all $a,b\in\rline$ and any $\epsilon>0$) implies the coercivity of $a_F$. Hence $a_F$ determines an operator $\widetilde A_F$ in the sense that $\Dom(\widetilde A_F) =\setm{x_F\in V_F}{ {\overline{a_F(x_F,\cdot)}} \mbox{ has an extension to } \Lin(X_F,\C)}$ and
$\iprod{-\widetilde A_F x_F}{\psi_F}=a_F(x_F,\psi_F)$ for all $x_F\in \Dom(\widetilde A_F)$ and $\psi_F\in V_F$. This $\widetilde A_F$ is the generator of a semigroup on $X_F$. We will complete this step by showing that $\widetilde A_F$ and $A_F$ are the same operators.

Suppose that $x_F=(y,\phi,u)$ belongs to $\Dom(A_F)$. Then $A\phi+Bu\in X$. Since $A\in\Lscr(X,X_{-1})$ and $B\in\Lscr(U,V^*)$, we infer from \eqref{eq:embed} that $A\phi\in V^*$. Using this and the discussion below \eqref{eq:embed} regarding the bijectivity of $\lambda  - A$ we can conclude that $\phi\in V$. Therefore $x_F\in V_F$. Now for this $x_F$ and each $\psi_F=(\tilde y, \psi, \tilde u)\in V_F$ we get using \eqref{eq:aplusb}, $A\phi+Bu\in X$ and the expression for $A_F$ that
\begin{align*}
  a_F(x_F,\psi_F) &= \gg_1 \iprod{y}{\tilde y}_Y- \iprod{C\phi}{\tilde y}_Y
  + a(\phi,\psi)-b(u,\psi) + \gg_2\iprod{u}{\tilde u}_U\\
  &= \gg_1 \iprod{y}{\tilde y}_Y- \iprod{C\phi}{\tilde y}_Y -\iprod{A\phi+Bu}{\psi}_{V^\ast,V} + \gg_2\iprod{u}{\tilde u}_U \\
  &= \gg_1 \iprod{y}{\tilde y}_Y- \iprod{C\phi}{\tilde y}_Y -\iprod{A\phi+Bu}{\psi}_X + \gg_2\iprod{u}{\tilde u}_U \\
  &= -\iprod{A_F x_F}{\psi_F}_{X_F}.
\end{align*}
The expression on the right-hand side implies that $\overline{a_F(x_F,\cdot)}$ has an extension to $\Lin(X_F,\C)$, which means that $x_F\in \Dom(\widetilde A_F)$ and $\widetilde A_F x_F = A_F x_F$. We have now shown that $\Dom(A_F) \subset \Dom(\widetilde A_F)$ and $A_F  x_F=  \widetilde A_F x_F $ for $x_F\in \Dom(A_F)$. Since $A_F$ and $\widetilde A_F$ are both generators of semigroups, for a sufficiently large $\lambda>0$ both $\lambda  - A_F$ and  $\lambda  -\widetilde A_F$ are bijections from $\Dom(A_F)$ to $X_F$ and  $\Dom(\widetilde A_F)$ to $X_F$, respectively. Thus
$$ (\lambda  - \widetilde A_F) \Dom(\widetilde A_F) =  X_F = (\lambda  -  A_F) \Dom(A_F) = (\lambda  -  \widetilde A_F) \Dom(A_F).$$
Comparing the first and last terms in the above expression we get  $\Dom(A_F) = \Dom(\widetilde A_F)$, which implies that $A_F=\widetilde A_F$. Thus $A_F$ is indeed determined by the form $a_F$ and Step 1 of the proof is complete.

\noindent
{\bf Step 2.} Let $\phi_F=(y,\phi,u)\in V_F$. Since $(V^n)_{n\in\N}$ has the $V$-approximation property, there exists a sequence $(\phi_n)_{n\in\N}$ with $\phi_n\in V^n$ such that $\norm{\phi_n-\phi}_V\to 0$ as $n\to\infty$. Clearly $\phi_{F,\,n} = (y,\phi_n,u)$ belongs to the finite-dimensional subspace $V_F^n=Y\times V^n\times U$ of $V_F$ for all $n\in\N$ and $\norm{\phi_{F,\,n}-\phi_F}_{V_F}\to 0$ as $n\to\infty$. Therefore $(V^n_F)_{n\in\N}$ has the $V_F$-approximation property. We will now show that $(A_F^n, B_F^n, C_F^n)$ defined in~\eqref{eq:AFnBFnCFn} is the Galerkin approximation of $(A_F,B_F,C_F)$ on $V_F^n$. From the definitions of $B_F$, $C_F$, $B_F^n$ and $C_F^n$ it is evident that
\begin{align}
  \iprod{B_F^n u}{\psi_F} &= \iprod{B_F u}{\psi_F}, \qquad u\in U,~\psi_F\in V_F^n, \label{eq:BFnGal}\\
  \iprod{C_F^n \phi_F}{y} &= \iprod{C_F \phi_F}{y}, \qquad \phi_F\in V_F^n, ~y\in Y. \label{eq:CFnGal}
\end{align}
Consider any $\phi_F=(y_1,\phi,u_1)$ and $\psi_F=(y_2,\psi,u_2)$ belonging to $V_F^n$. Since $\phi,\psi\in V^n$, we have $C\phi=C^n\phi$, $a(\phi,\psi)=\iprod{-A^n \phi}{\psi}_X$, and $b(u_1,\psi)=\iprod{B^n u_1}{\psi}_X$. This implies that
\begin{align*}
\qquad& \hspace{-8mm} \iprod{-A_F^n \phi_F}{\psi_F}_{X_F} \\
&= \gg_1 \iprod{y_1}{y_2}_Y- \iprod{C^n\phi}{y_2}_Y
- \iprod{A^n\phi}{\psi}_X- \iprod{B^n u_1}{\psi}_U
+ \gg_2\iprod{u_1}{u_2}_U \\
&= \gg_1 \iprod{y_1}{y_2}_Y- \iprod{C\phi}{y_2}_Y
+ a(\phi,\psi)-b(u_1,\psi)
+ \gg_2\iprod{u_1}{u_2}_U \\
&= a_F(\phi_F,\psi_F).
\end{align*}
This together with \eqref{eq:BFnGal}--\eqref{eq:CFnGal} and Definition~\ref{def:GalApprox} implies that $(A_F^n,B_F^n,C_F^n)$ is the Galerkin approximation of $(A_F,B_F,C_F)$ on $V_F^n$.

\noindent
{\bf Step 3.} Lemma~\ref{lem:FSysStabDetect} shows that the system $(A_F,B_F,C_F)$ is exponentially stabilisable and detectable. With this all the assumptions imposed on $(A,B,C)$ and $(V^n)_{n\in\N}$ in Theorem \ref{thm:RobContrBackgroundThm} are satisfied by $(A_F,B_F,C_F)$ and $(V^n_F)_{n\in\N}$ (see Steps 1 and 2). Hence it follows from Theorem \ref{thm:RobContrBackgroundThm} that for all $n,r\in \N$ sufficiently large with $r<n$, the controller $(a_c,b_c,c_c,d_c)$ consisting of the  matrices
$$(A_c(n,r),B_c(n,r),C_c(n,r),D_c(n,r))$$
obtained by applying the reduced-order controller design algorithm to  $(A_F^n,$ $B_F^n,C_F^n)$ stabilizes the system $(A_F,B_F,C_F)$ exponentially. Since the state operator associated with the closed-loop system consisting of the filtered system $(A_F,B_F,C_F)$ and the controller $(a_c,b_c,c_c,d_c)$ is the same as the state operator associated with the closed-loop system consisting of the plant \eqref{eq:plantintro} and the controller \eqref{eq:filtercontrintro}, it follows that the controller \eqref{eq:filtercontrintro} stabilizes the plant \eqref{eq:plantintro} exponentially. The claim about the robustness of this controller with respect to small bounded perturbations $\delta A$, $\delta B$, and $\delta C$ follows directly from the robustness property in Theorem \ref{thm:RobContrBackgroundThm}.
\end{proof}

\subsection{Controller design for general unbounded input and output operators}
\label{sec:Case2}

In this section we design a stabilizing controller of the form~\eqref{eq:filtercontrintro} for the plant \eqref{eq:plantintro} without any additional assumptions on $B\in \Lin(U,X_{-1})$ and $C\in \Lin(X_1,Y)$ beyond those in Assumptions \ref{ass:Aform} and \ref{ass:StabDetect}.
In this process we utilise the state transformation introduced in Lemma~\ref{lem:ATsys}.
To this end, we fix $\gb\in \rho(A) \cap \overline{\C_+}$, and define $B_\gb=(\gb-A)\inv B\in \Lin(U,X)$ and $C_\gb = C(\gb-A)\inv\in \Lin(X,Y)$. In general, explicit expressions  for the finite-rank operators $B_\gb$, $C_\gb$, and $P(\gb)=C(\gb-A)\inv B$ may not be available. We assume instead that for each $\kappa>0$ we can approximate these operators with (computable) operators $B_\gb^\kappa\in \Lin(U,X)$, $C_\gb^\kappa\in \Lin(X,Y)$, and $P^\kappa(\gb)\in \Lin(U,Y)$ which \vspace{-2mm} satisfy
\begin{subequations}
\label{eq:BbCbPbApprox}
\eqn{
\norm{B_\gb^\kappa-B_\gb}_{\Lin(U,X)} &\leq \kappa, \\
\norm{C_\gb^\kappa-C_\gb}_{\Lin(X,Y)} &\leq \kappa, \\
\norm{P^\kappa(\gb)-P(\gb)}_{\Lin(U,Y)} &\leq \kappa.
}
\end{subequations}
These approximations can be based on, for instance, a Finite Element approximation with higher order basis elements compared to those in $V^n$.
If $B_\gb$, $C_\gb$ and $P(\gb)$ have explicit expressions (which is the case in certain one-dimensional PDE systems), we can simply define $B_\gb^\kappa=B_\gb$, $C_\gb^\kappa=C_\gb$, and
$P^\kappa(\gb)=P(\gb)$ for all $\kappa>0$.

We denote by $(A^n,B_\gb^{\kappa,n},C_\gb^{\kappa,n})$
the Galerkin approximation of $(A,B_\gb^\kappa,C_\gb^\kappa)$ on $V^n$ (in the sense of Definition~\ref{def:GalApprox}).
Using these approximations, we define
$(A_T^{\kappa,n},B_T^{\kappa,n},C_T^{\kappa,n})$ on the space
$V_F^n=Y\times V^n\times U$ by
\eq{
 A_T^{\kappa,n} &=
 \pmat{-\ggy&(\gb+\gg_1) C_\gb^{\kappa,n}&P_{\gb,\gg_1,\gg_2}^\kappa
 \\0&A^n&B_\gb^{\kappa,n} (\gb+\ggu)\\0&0&-\ggu}, \quad
 B_T^{\kappa,n} = \pmat{P^{\kappa}(\gb)(\gb+\ggu)\inv\\-B_\gb^{\kappa,n}\\I},\\
 C_T^{\kappa,n} &=\pmat{I,\,-C_\gb^{\kappa,n},\, -C_\gb^\kappa B_\gb^\kappa - P^{\kappa}(\gb)(\gb+\ggu)\inv},
}
where $P_{\gb,\gg_1,\gg_2}^{\kappa}=
(\gb+\gg_1) (C_\gb^{\kappa} B_\gb^{\kappa} +P^{\kappa}(\gb)(\gb+\ggu)\inv)$.

Our main result below shows that if $(a_c,b_c,c_c,d_c)$ is the controller obtained by applying the reduced-order controller design algorithm in Section~\ref{sec:RedOrd} to $(A_T^{\kappa,n},B_T^{\kappa,n},C_T^{\kappa,n})$ with $\kappa>0$ sufficiently small, then the filter-based controller in \eqref{eq:filtercontrintro} with this $(a_c,b_c,c_c,d_c)$ stabilises the plant \eqref{eq:plantintro}. Moreover, the obtained controller is robust to small bounded perturbations in $(A,B,C)$.

\begin{theorem} \label{thm:StabContrGen}
Suppose that the operators $(A,B,C)$ and the spaces $(V^n)_{n\in\nline}$ satisfy Assumptions \textup{\ref{ass:Aform}}, \textup{\ref{ass:StabDetect}} and \textup{\ref{ass:Vnspaces}}. Fix $\ggy,\ggu>0$. Then for all $n,r\in \N$ sufficiently large with $r<n$, the controller in \eqref{eq:filtercontrintro} with $(a_c,b_c,c_c,d_c)$ being the matrices
$$(A_c(n,r),B_c(n,r),C_c(n,r),D_c(n,r))$$
obtained by applying the reduced-order controller design algorithm to  $(A_T^{\kappa,n},$ $B_T^{\kappa,n},C_T^{\kappa,n})$ with $\kappa$ chosen sufficiently small stabilizes the plant \eqref{eq:plantintro} exponentially. Furthermore, there exists a $\mu>0$ independent of $n$, $r$, and $\kappa$ such that the same controller stabilizes \eqref{eq:plantintro} with $(A+\delta A, B+\delta B, C + \delta C)$ in place of $(A,B,C)$ exponentially provided that
$$ \|\delta A\|_{\Lscr(X)}<\mu, \quad \|\delta B\|_{\Lscr(U,X)}<\mu, \quad \|\delta C\|_{\Lscr(X,Y)}<\mu.$$
\end{theorem}

\begin{proof}
Let $(A_T,B_T,C_T)$ be as in Lemma~\ref{lem:ATsys}. Replacing $B_\gb$ and $C_\gb$ with their approximations $B_\gb^\kappa$ and $C_\gb^\kappa$ in the expressions for $(A_T,B_T,C_T)$ we get
\begin{align*}
A_T^\kappa &=
\pmat{-\ggy&(\gb+\gg_1) C^\kappa_\gb&P^\kappa_{\gb,\gg_1,\gg_2}
 \\0&A&B_\gb^\kappa(\gb+\ggu)\\0&0&-\ggu}, \quad
B_T^\kappa = \pmat{P^\kappa(\gb)(\gb+\ggu) \inv\\-B_\gb^\kappa\\I},\\
C_T^\kappa &=\pmat{I,\,-C_\gb^\kappa,\, -C_\gb^\kappa B_\gb^\kappa - P^\kappa(\gb)(\gb+\ggu)\inv}
\end{align*}
with $\Dom(A_T^\kappa)=Y\times \Dom(A)\times U$ and $P^\kappa_{\gb,\gg_1,\gg_2}=
(\gb+\gg_1) (C_\gb^\kappa B_\gb^\kappa +P^\kappa(\gb)(\gb+\ggu)\inv)$.
We will complete the proof in 3 steps. In Step 1 we will show that $A_T^\kappa$ is determined by a bounded, weakly coercive sesquilinear form $a_T^\kappa(\cdot,\cdot):V_F\times V_F\to \C$, where $V_F=Y \times V \times U$. We will then show in Step 2 that $(A_T^{\kappa,n},B_T^{\kappa,n},C_T^{\kappa,n})$ is the Galerkin approximation of $(A_T^\kappa,B_T^\kappa,C_T^\kappa)$ on $V_F^n$. Finally, in Step 3 we will appeal to Theorem \ref{thm:RobContrBackgroundThm} and Remark \ref{rem:robustness} to conclude that the claims regarding stability and robustness in this theorem statement hold.

\noindent
{\bf Step 1.}
Recall that $V$ is continuously embedded in $X$ and $\norm{\phi_F}_{X_F}^2=\norm{y}_Y^2+\norm{\phi}_X^2+\norm{u}_U^2$ and $\norm{\phi_F}_{V_F}^2=\norm{y}_Y^2+\norm{\phi}_V^2+\norm{u}_U^2$ for $\phi_F = (y,\phi,u) \in V_F$. Consider the sesquilinear form  $a_T^\kappa(\cdot,\cdot):V_F\times V_F\to \C$ defined by
\begin{align*}
 a_T^\kappa(\phi_F,\psi_F) =\ & \ggy\iprod{y_1}{y_2}_Y - \iprod{ (\gb+\gg_1) C^\kappa_\gb \phi}{y_2}_Y - \iprod{P^\kappa_{\gb, \gg_1, \gg_2}u_1}{y_2}_Y \\
 &+ a(\phi,\psi) - \iprod{B_\gb^\kappa(\gb+\ggu)u_1}{\psi}_X+ \gg_2\iprod{u_1}{u_2}_U
\end{align*}
for $\phi_F=(y_1,\phi,u_1)\in V_F$ and $\psi_F=(y_2,\psi,u_2)\in V_F$.
The boundedness and weak coercivity of $a_T^\kappa$ follow from the boundedness and weak coercivity of $a(\cdot,\cdot): V\times V\to \C$ and the boundedness of the operators $B_\gb^\kappa$, $C^\kappa_\gb$ and $P^\kappa_{\gb, \gg_1, \gg_2}$. Indeed, let the constants $c_0,c_1,\lambda>0$ be such that
$|a(\phi,\psi)| \leq c_0\norm{\phi}_V \norm{\psi}_V$ and $\re a(\phi,\phi)+ \gl\norm{\phi}_X^2\geq c_1\norm{\phi}_V^2$ for all $\phi,\psi\in V$ and the constants $c_2,c_3,c_4>0$ be such that  $\|B_\gb^\kappa\|_{\Lscr(U,X)}\leq c_2$, $\|C^\kappa_\gb\|_{\Lscr(X,Y)} \leq c_3$ and $\|P^\kappa_{\gb, \gg_1, \gg_2}\|_{\Lscr(U,Y)} \leq c_4$. Then clearly $|a_T^\kappa(\phi_F,\psi_F)|\leq c \norm{\phi_F}_{V_F} \norm{\psi_F}_{V_F}$ for some $c$ independent of $\phi_F$ and $\psi_F$, and so $a_T^\kappa$ is bounded. Furthermore, for all $\phi_F=(y,\phi,u)\in V_F$ we have
\begin{align*}
 \re a_T^\kappa (\phi_F,\phi_F) &= \gg_1 \norm{y}_Y^2 - \re \iprod{(\gb+\gg_1) C^\kappa_\gb \phi}{y}_Y - \re \iprod{P^\kappa_{\gb, \gg_1, \gg_2}u}{y}_Y \\
 &\quad+ \re a(\phi,\psi) - \re \iprod{B_\gb^\kappa(\gb+\ggu)u}{\phi}_X+ \gg_2\norm{u}_U^2\\
 &\geq \gg_1 \norm{y}_Y^2 - c_3|\beta+\gg_1|\norm{\phi}_X \norm{y}_Y - c_4\norm{u}_U\norm{y}_Y
 \\
 &\quad + c_1 \norm{\phi}_V^2 - \gl \norm{\phi}_X^2 - c_2|\beta+\gg_2| \norm{u}_U\norm{\phi}_X + \gg_2 \norm{u}_U^2.
\end{align*}
The above estimate together with the Young's inequality ($ab\leq \epsilon a^2+b^2/\epsilon$ for all $a,b\in\rline$ and any $\epsilon>0$) implies the weak coercivity of $a_T^\kappa$.
We can deduce that $A_T^\kappa$ is determined by the form $a_T^\kappa$ using an argument which is analogous to the one in Step 1 of the proof of Theorem~\ref{thm:StabContrMild} (now the argument is slightly simpler due to the fact that $A$ is the only unbounded element in $A_T^\kappa$).

\noindent
{\bf Step 2.} We will now show that $(A_T^{\kappa,n}, B_T^{\kappa,n}, C_T^{\kappa,n})$ is the Galerkin approximation of $(A_T^\kappa, B_T^\kappa, C_T^\kappa)$ on $V_F^n$. Recall that $B_\gb^{\kappa,n}$ and $C_\gb^{\kappa,n}$ are the Galerkin approximations of $B_\gb^\kappa$ and $C_\gb^\kappa$. From the definitions of $B_T^\kappa$, $C_T^\kappa$, $B_T^{\kappa,n}$ and $C_T^{\kappa,n}$ it is evident that
\begin{align}
  \iprod{B_T^{\kappa,n} u}{\psi_F} &= \iprod{B_T^\kappa u}{\psi_F}, \qquad u\in U,~\psi_F\in V_F^n, \label{eq:BTnGal}\\
  \iprod{C_T^{\kappa,n} \phi_F}{y} &= \iprod{C_T^\kappa \phi_F}{y}, \qquad \phi_F\in V_F^n, ~y\in Y. \label{eq:CTnGal}
\end{align}
Consider any $\phi_F=(y_1,\phi,u_1)$ and $\psi_F=(y_2,\psi,u_2)$ belonging to $V_F^n$. Since $\phi,\psi\in V^n$, we have $C_\gb^\kappa\phi=C_\gb^{\kappa,n}\phi$, $a(\phi,\psi)=\iprod{-A^n \phi}{\psi}_X$, and $\iprod{B_\gb^\kappa u_1}{\psi}_X=\iprod{B_\gb^{\kappa,n} u_1}{\psi}_U$. This implies that
\begin{align*}
 \iprod{-A_T^{\kappa,n} \phi_F}{\psi_F}_{X_F} \ &= \ggy\iprod{y_1}{y_2}_Y - \iprod{ (\gb+\gg_1) C^{\kappa,n}_\gb \phi}{y_2}_Y - \iprod{P^\kappa_{\gb, \gg_1, \gg_2}u_1}{y_2}_Y \\
 &\ \ \quad -\iprod{A^n\phi}{\psi}_X - \iprod{B_\gb^{\kappa,n} (\gb+\ggu)u_1}{\psi}_X+ \gg_2\iprod{u_1}{u_2}_U\\
 \ &= \ggy\iprod{y_1}{y_2}_Y - \iprod{ (\gb+\gg_1) C^{\kappa}_\gb \phi}{y_2}_Y - \iprod{P^\kappa_{\gb, \gg_1, \gg_2}u_1}{y_2}_Y \\
 &\ \ \quad +a(\phi,\psi) - \iprod{B_\gb^{\kappa} (\gb+\ggu)u_1}{\psi}_X+ \gg_2\iprod{u_1}{u_2}_U\\
 \ &= a_T^\kappa(\phi_F,\psi_F).
\end{align*}
This together with \eqref{eq:BTnGal}--\eqref{eq:CTnGal} and Definition \ref{def:GalApprox} implies that $(A_T^{\kappa,n}, B_T^{\kappa,n}, $ $C_T^{\kappa,n})$ is the Galerkin approximation of $(A_T^\kappa, B_T^\kappa, C_T^\kappa)$ on $V_F^n$.

\noindent
{\bf Step 3.} Lemma~\ref{lem:FSysStabDetect} shows that the system $(A_F,B_F,C_F)$ is exponentially stabilisable and detectable. Hence the system $(A_T,B_T,C_T)$, which is obtained from $(A_F,B_F,C_F)$ via the bounded and invertible coordinate transformation $Q_\beta$, is also exponentially stabilisable and detectable. Since  $A_T^\kappa = A_T + \Delta A_\kappa$, $B_T^\kappa = B_T + \Delta B_\kappa$ and $C_T^\kappa = C_T + \Delta C_\kappa$ with $\Delta A_\kappa \in \Lscr(X_F)$, $\Delta B_\kappa \in \Lscr(U,X_F)$, $\Delta C_\kappa \in \Lscr(X_F,Y)$ and since~\eqref{eq:BbCbPbApprox} imply
\begin{equation} \label{eq:Deltakappa}
 \lim_{\kappa\downarrow 0}\|\Delta A_\kappa\|_{\Lscr(X_F)}= \lim_{\kappa\downarrow 0}\|\Delta B_\kappa \|_{\Lscr(U,X_F)}= \lim_{\kappa\downarrow 0}\|\Delta C_\kappa\|_{\Lscr(X_F,Y)}=0,
\end{equation}
 the system $(A_T^\kappa,B_T^\kappa,C_T^\kappa)$ is exponentially stabilisable and detectable for all $\kappa$ sufficiently small. In Step 2 of the proof of Theorem~\ref{thm:StabContrMild} we showed that $(V^n_F)_{n\in\N}$ has the $V_F$-approximation property.
With this all the assumptions imposed on $(A,B,C)$ and $(V^n)_{n\in\N}$ in Theorem \ref{thm:RobContrBackgroundThm} are satisfied by $(A_T^\kappa,B_T^\kappa,C_T^\kappa)$ and $(V^n_F)_{n\in\N}$ (see Steps 1 and 2) for $\kappa$ sufficiently small. Hence it follows from Theorem \ref{thm:RobContrBackgroundThm} that for a fixed $\kappa$ sufficiently small and all $n,r\in \N$ sufficiently large with $r<n$, the controller $(a_c,b_c,c_c,d_c)$ consisting of the  matrices
$$(A_c(n,r),B_c(n,r),C_c(n,r),D_c(n,r))$$
obtained by applying the reduced-order controller design algorithm to  $(A_T^{\kappa,n},$ $B_T^{\kappa,n},C_T^{\kappa,n})$ stabilizes the system $(A_T^\kappa,B_T^\kappa,C_T^\kappa)$ exponentially. Since the operators $(A_T^\kappa,B_T^\kappa,C_T^\kappa)$ are bounded perturbations of $(A_T,B_T,C_T)$ with the perturbations $\Delta A_\kappa$, $\Delta B_\kappa$ and $\Delta C_\kappa$ satisfying \eqref{eq:Deltakappa}, it follows from the discussion in Remark~\ref{rem:robustness} that the obtained controller stabilizes the system $(A_T,B_T,C_T)$ exponentially provided that the controller is designed by fixing $\kappa$ sufficiently small. The same controller also stabilizes the system $(A_F,B_F,$ $C_F)$ exponentially because $(A_T,B_T,C_T)$ is obtained from $(A_F,B_F,C_F)$ using a bounded and boundedly invertible change of coordinates.
 Finally, since the state operator associated with the closed-loop system consisting of the filtered system $(A_F,B_F,C_F)$ and the controller $(a_c,b_c,c_c,d_c)$ is the same as the state operator associated with the closed-loop system consisting of the plant \eqref{eq:plantintro} and the controller \eqref{eq:filtercontrintro}, it follows that the controller \eqref{eq:filtercontrintro} stabilizes the plant \eqref{eq:plantintro} exponentially. The robustness of this controller to small bounded perturbations $\delta A$, $\delta B$, $\delta C$ claimed in the statement of this theorem follows directly from the robustness property in Theorem \ref{thm:RobContrBackgroundThm} and the discussion in Remark \ref{rem:robustness}.
\end{proof}

\section{Controller Design Examples for PDE Systems}
\label{sec:PDEs}

\subsection{One-dimensional reaction-diffusion equation with Dirichlet input and Neumann output}

In this section we design a controller to stabilise a one-dimensional reaction-diffusion equation on the interval $[0,1]$ with a  Dirichlet boundary input and a Neumann boundary output. More precisely, we consider the system
\begin{align*}
  &w_t(\xi,t) = w_{\xi\xi}(\xi,t) + 16 w(\xi,t) \FORALL \xi\in(0,1),\\
  &w(0,t)=0, \qquad w(1,t)=u(t), \\
  &y(t) = w_\xi(0,t), \quad w(\xi,0)=w_0(\xi)
\end{align*}
for all $\xi\in (0,1)$ and $t\ge0$.
Here $w(\xi,t)$ is the temperature at the position $\xi$ and at time $t$, $u(t)\in\cline$ is the control input, and $y(t)\in\cline$ is the measured output. The above system can be recast as an abstract control system with state $x(t)=w(\cdot,t)$ on the space $X=L^2(0,1)$ and with the form
\begin{align}
  &\dot x(t) = A x(t) + B u(t), \label{eq:abs1}\\
  & y(t) = C x(t). \label{eq:abs2}
\end{align}
The domain of the operator $A$ is
$$ \Dom(A)=\big\{\phi\in H^2(0,1) \m\big|\m \phi(0)=\phi(1)=0 \big\} $$ and $A\phi=\phi''+16\phi$ for all $\phi\in\Dom(A)$. The control operator is $B=\delta'(1)$ (the derivative of the Dirac pulse at $\xi=1$) and the observation operator $C$ is defined by $C\phi=\phi'(0)$ for all $\phi\in \Dom(C):=H^2(0,1)$.

Let $V=\big\{\phi\in H^1(0,1) \m\big|\m \phi(0)=\phi(1)=0 \big\}$ with the norm $\|\phi\|_V=\|\phi'\|_X$. We define the sesquilinear form $a:V\times V \to \cline$ as
$$ a(\phi, \psi) = \langle \phi', \psi'\rangle_X - 16 \langle \phi, \psi \rangle_X \FORALL \phi,\psi\in V. $$
Note that $\|\phi\|_X \leq \|\phi\|_V$ for all $\phi\in V$ due to the Poincar\'e inequality. This implies that $|a(\phi, \psi)|\leq 17 \|\phi\|_V \|\psi\|_V$ and $a(\phi, \phi) \geq \|\phi\|_V^2 -16 \|\phi\|_X$ for all $\phi,\psi\in V$, and thus the seqsquilinear form $a(\cdot,\cdot)$ is bounded and weakly coercive. Therefore $a(\cdot,\cdot)$ determines an operator as in Assumption~\ref{ass:Aform}, and it is easy to check that this operator is precisely $A$ defined above. It is well-known that $A$ has compact resolvents, and $0\in \rho(A)$.
From standard calculations it follows that $B\in\Lscr(\cline,X_{-1})$ and $C\in\Lscr(X_1,\cline)$.
Since $B$ and $C$ are not $V$-bounded, we will design a stabilising reduced-order controller using the approach in Section~\ref{sec:Case2}. For this particular system it is possible to compute the operators $B_\gb$, $C_\gb$, and $P(\gb)$ explicitly, and we will do this for $\gb=0$.

We begin by verifying that $(A,B,C)$ satisfies Assumptions~\ref{ass:Aform} and~\ref{ass:StabDetect}.
We compute $A^{-1}B$ by solving the boundary value problem
\eq{
& z''(\xi)+16 z(\xi)=0, \qquad \xi \in (0,1)\\
& z(0)=0, \quad z(1)=1
}
to obtain $[A^{-1}B](\xi)= \sin(4\xi)/\sin(4)$. Clearly $A^{-1}B\in \Dom(C)$ and $CA^{-1}B=4/\sin(4)$. From the above discussion it follows that Assumption~\ref{ass:Aform} holds for the triple $(A,B,C)$. The spectrum of $A$ consists of eigenvalues $\lambda_n=-n^2\pi^2+16$ (for $n=1,2,\ldots$) with the corresponding normalized eigenfunctions being $\phi_n=\sqrt{2}\sin(n\pi \xi)$. Recall the notation $\sigma_+$, $P_+$, $X_+$, $A_+$, $B_+$ and $C_+$ from Assumption~\ref{ass:StabDetect}. Clearly, in this example, $\sigma_+=\{\lambda_1\}$ and $P_+$ is defined as $P_+ \phi = \langle \phi, \phi_1 \rangle_X\, \phi_1$ for all $\phi\in X$. From this we can compute that $X_+=\{a\phi_1 \m\big|\m a\in\cline\}$,
$$ A_+ \phi = \lambda_1 \phi, \qquad C_+ \phi = \phi'(0) \FORALL \phi\in X_+, $$
$$ B_+ v = -v \phi_1'(1) \phi_1 \FORALL v\in \cline. $$
Note that $(A_+,B_+,C_+)$ is observable and controllable. So Assumption~\ref{ass:StabDetect} holds. Finally, let $V^n={\rm span}\{\phi_1,\phi_2,\ldots \phi_n\}$. Since the eigenfunctions $\phi_1$, $\phi_2$, $\phi_3\ldots$ form an orthonormal basis for $V$, it follows that Assumption~\ref{ass:Vnspaces} holds. Thus all the assumptions in Theorem \ref{thm:StabContrGen} hold.

To design the stabilising controller, we will construct the finite-dimensional transformed systems in Section~\ref{sec:Case2}.
In this example we can compute $B_\beta$, $C_\beta$,  $P(\beta)$ and $P_{\beta, \gamma_1,\gamma_2}$ explicitly, and thus we may apply our design algorithm to the system $(A_T^n,B_T^n,C_T^n)$ which is defined analogously to $(A_T^{\kappa,n},B_T^{\kappa,n},C_T^{\kappa,n})$ but with $B_\beta$, $C_\beta$,  $P(\beta)$ and $P_{\beta, \gamma_1,\gamma_2}$ in place of their approximations.
We choose $\gb=0$
and let $\gamma_1=\gamma_2=1$ in the input and output filters.
 Our previous computations already yield expressions for $B_\gb=-A\inv B$ and $P(\gb)=-C A\inv B$.
To compute $C_\gb=-CA\inv $, we let $f\in X$
 and solve the boundary value problem
$$ z''(\xi)+16 z(\xi)=-f, \quad \forall \xi\in(0,1), \quad z(0)=0, \quad z(1)=0. $$
Applying $C$ to the solution $z$ to get
$$ C_\gb f=- CA^{-1}f = -\frac{\int_0^1 \sin (4(y-1)) f(y)\dd y}{\sin(4)}. $$
The above calculations imply that
\eq{
 [B_\gb](\xi) & = -\frac{\sin (4\xi)}{\sin(4)} \quad \forall \xi\in(0,1), \qquad
 P(\gb)= -\frac{4}{\sin (4)}, \\
 C_\gb B_\gb &= \frac{4 \cos(4)- \sin(4)}{8\sin^2(4)}, \qquad
P_{\gb,\gg_1,\gg_2}= C_\gb B_\gb + P(\gb).
}
As mentioned above, we
apply our design algorithm to $(A_T^n,B_T^n,C_T^n)$ which is defined analogously to $(A_T^{\kappa,n},B_T^{\kappa,n},C_T^{\kappa,n})$ but with $B_\beta$, $C_\beta$,  $P(\beta)$ and $P_{\beta, \gamma_1,\gamma_2}$ in place of their approximations (and which formally corresponds to the case where $\kappa=0$).

We have $V^n_F=\cline \times V^n \times  \cline$. An orthonormal basis for $V^n_F$ is given by
$$ \bbm{1 \\ 0 \\ 0}, \bbm{0 \\ 0 \\ 1}, \bbm{0 \\ \sqrt{2} \sin (\pi\xi) \\ 0}, \bbm{0 \\ \sqrt{2}\sin (2\pi\xi) \\ 0}, \ldots \bbm{0 \\ \sqrt{2}\sin (n\pi\xi) \\ 0}. $$
After a simple calculation, we get the following representations for $A_T^n$, $B_T^n$ and $C_T^n$ in this basis:
$$ A^n_T = \bbm{-1 & C_0 B_0 + P(0) & C_0\phi_1 & C_0\phi_2 & \cdots & C_0\phi_n \\
 0  & -1 & 0 & 0 & \cdots & 0 \\
 0  & \langle B_0, \phi_1\rangle & \lambda_1 & 0 & \cdots &  0 \\
 0  & \langle B_0, \phi_2\rangle & 0 & \lambda_2 & \cdots &  0 \\
 \vdots & \vdots & \vdots &  & \ddots &  \vdots\\
 0  & \langle B_0, \phi_n\rangle & 0 & 0 & \cdots &  \lambda_n}, $$
$$ B^n_T = \bbm{-\dfrac{4}{\sin(4)} & 1 & -\langle B_0, \phi_1\rangle & -\langle B_0, \phi_2\rangle & \cdots & -\langle B_0, \phi_n\rangle}^\top, $$
$$ C^n_T = \bbm{1 & -C_0 B_0-P(0) & -C_0 \phi_1 & -C_0\phi_2 & \cdots & -C_0\phi_n}. $$

\begin{figure}[h!]
\begin{center}
\includegraphics[width=0.7\linewidth]{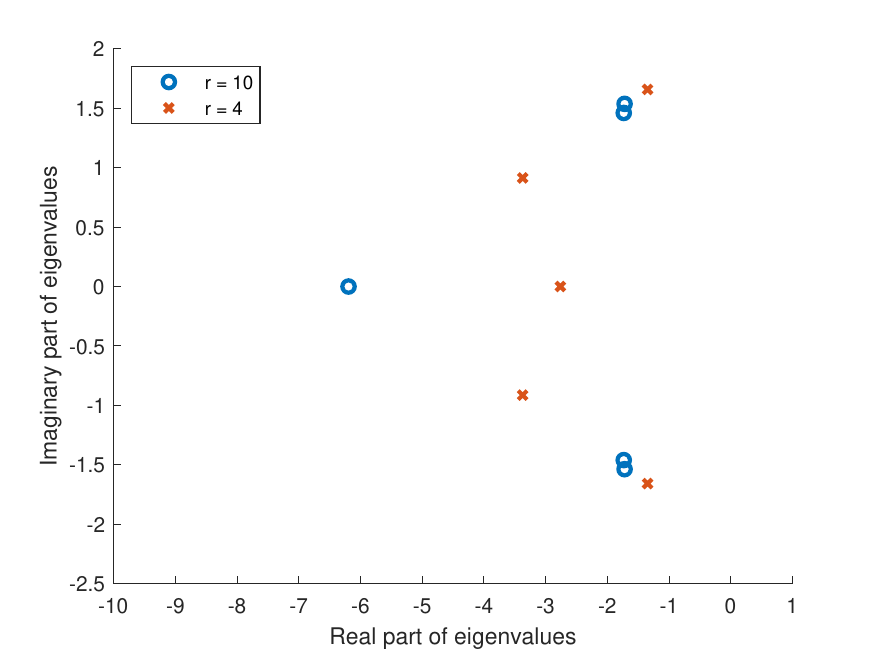}
\end{center}
\caption{Part of the closed-loop spectrum for the stabilised 1D reaction-diffusion equation with $n=10$ and with two reduction orders $r=10$ (blue circles) and $r=4$ (red crosses).}
\label{fig:1DheatCLspec}
\end{figure}

For numerical illustration, we first design a stabilizing controller for the 1D reaction-diffusion equation
with parameters $n=10$ and $r=10$. The eigenvalues of the closed-loop system, where the plant $(A,B,C)$ is approximated using a truncated eigenfunction expansion of $A$ with $n=100$ elements, are depicted in Figure~\ref{fig:1DheatCLspec}.
The eigenvalues have strictly negative real parts, which validates exponential closed-loop stability.
In the second part of the controller design, we apply model reduction by designing a controller with parameters $n=10$ and $r=4$. The eigenvalues of the closed-loop system depicted in Figure~\ref{fig:1DheatCLspec} again have strictly negative real parts, which implies that the reduced-order controller also stabilises the reaction-diffusion equation.
Figure \ref{fig:1DheatCLspec} only shows the closed-loop eigenvalues with real parts at least $-10$.

\subsection{A two-dimensional reaction-convection-diffusion equation}

In this example we consider a two-dimensional reaction-convection-diffusion equation on an annulus $\Omega=\{(x,y)\in \R^2 \ | \ 1<x^2+y^2< 4\}$.
The system has Neumann boundary inputs on two parts of the outer boundary of the annulus, and an averaged temperature measurement on two parts of the inner boundary.
The system is
\eq{
\frac{\partial w}{\partial t}(\xi,t) &= \nabla \cdot (c(\xi)\nabla w(\xi,t)) - v(\xi)\cdot \nabla w(\xi,t) + r(\xi)w(\xi,t)\\
c(\xi)\partial_\nu w(\xi,t) &= u_1(t), \hspace{2.1cm} \xi\in \Gamma_{i1}\\
c(\xi)\partial_\nu w(\xi,t) &= u_2(t), \hspace{2.1cm} \xi\in \Gamma_{i2}\\
c(\xi)\partial_\nu w(\xi,t) &= 0, \hspace{2.55cm} \xi\in \Gamma_0\\
w(\xi,0)&=w_0(\xi), \hspace{2cm} \xi\in \Omega\\
y(t) &= \left(\int_{\Gamma_{o1}} w(\xi,t)d\xi, \int_{\Gamma_{o2}} w(\xi,t)d\xi\right)^\top
}
for $\xi\in \Omega$ and $t\ge0$, where $\partial_\nu$ denotes the outward normal derivative.
Here we define
\eq{
\Gamma_{i1}&=\{2e^{i\theta} \ | \ 0\le \theta\le \pi/2\}\\
\Gamma_{i2}&=\{2e^{i\theta} \ | \ \pi\le \theta\le 3\pi/2\}\\
 \Gamma_{o1}&=\{e^{i\theta} \ | \ 0\le \theta\le \pi/2\}\\
 \Gamma_{o2}&=\{e^{i\theta} \ | \ \pi\le \theta\le 3\pi/2\}
}
 and $\Gamma_0=\partial\Omega \setminus (\Gamma_{i1}\cup\Gamma_{i2})$.
In this example we let $c(\xi)\equiv 1$ and $r(\xi)\equiv 0.5$, and consider a divergence-free velocity field defined by $v(\xi)=(-\xi_2,\xi_1)^\top/\sqrt{\xi_1^2+\xi_2^2}$ for $\xi=(\xi_1,\xi_2)^\top\in \Omega$.
The system has 3 unstable eigenvalues, and cannot be stabilised using static output feedback.

The partial differential equation can be represented as an abstract linear system similarly as in~\cite{ByrGil02} on $X=L^2(\Omega)$. In particular, we define $A: \Dom(A)\subset X\to X$ by
\eq{
A x= \nabla \cdot (c\nabla x) - v\cdot \nabla x + rx, \qquad x\in \Dom(A),
}
where $\Dom(A)=\{w\in H^2(\Omega) \textrm{ such that } \partial_\nu w \big|_{\partial \Omega}=0\}$. The operator $A$ is determined by a sesquilinear form $a(\cdot,\cdot)$ on $V:=H^1(\Omega)$ given by
\eq{
a(x,z)
= \int_\Omega c(\xi) \nabla x(\xi)\cdot \conj{\nabla z(\xi)}+ (v(\xi)\cdot \nabla x(\xi)) \conj{x(\xi)} - r(\xi)x(\xi)\conj{z(\xi)}d\xi
}
for $x,z\in V$.
Similarly as in~\citel{BanKun84}{Sec.~3} it is straightforward to show that  $a(\cdot,\cdot)$ is bounded and weakly coercive, and
that
\eq{
 \Dom(A) =\setm{x\in V}{ \conj{a(x,\cdot)} \mbox{ has an extension to } \Lin(X,\C)}
}
and
$\iprod{-Ax}{\psi}=a(x,\psi)$ for all $x\in \Dom(A)$ and $\psi\in V$.
Thus $A$ satisfies the conditions in Assumption~\ref{ass:Aform}. In our situation, the input and output operators in the abstract system representation satisfy
\eq{
B u = \delta_{\Gamma_{i1}} u_1+\delta_{\Gamma_{i2}} u_2, \qquad Cx = \left(\int_{\Gamma_{o1}}x(\xi)d\xi, \int_{\Gamma_{o2}}x(\xi)d\xi\right)^\top
}
for $u=(u_1,u_2)^\top\in \C^2$ and $x\in V$, where $\delta_{\Gamma_{ik}}$ is the Dirac delta distribution on $\Gamma_{ik}$, $k=1,2$. We in particular have $B\in \Lin(\C^2,V^\ast)$ and $C\in \Lin(V,\C^2)$ and, since $(\lambda  - A)^{-1}\in\Lscr(V^*,V)$ for all $\lambda\in\cline$ with $\Re\lambda$ sufficiently large (see discussion below \eqref{eq:AextV}), $B$ and $C$ satisfy the conditions in Assumption~\ref{ass:Aform}. Thus we are in a position to use the controller design in Section~\ref{sec:Case1}.

In the finite-dimensional controller design we use standard Finite Element approximations with affine basis elements. This approximation scheme satisfies the conditions in Assumption~\ref{ass:Vnspaces}.
The operator $A$ has compact resolvents, its eigenvalues have a uniform gap and the unstable subspace $X_+:=P_+X$ of the operator $A$ is finite-dimensional. From the Babuška-Osborn theory, the individual eigenvalues and eigenvectors of the Finite Element approximation $A_n$ approximate the eigenvalues and eigenfunctions of $A$ in the norm $\norm{\cdot}_V$. Since the FEM subspaces $V^n$ satisfy Assumption~\ref{ass:Vnspaces} and since $B\in \Lin(\C^2,V^\ast)$ and $C\in \Lin(V,\C^2)$, we can numerically test the controllability and observability of $(A_+,B_+,C_+)$ in Assumption~\ref{ass:StabDetect} using the FEM approximation $(A_n,B_n,C_n)$ for large $n\in\N$. More precisely, we can deduce that $(A_+,B_+,C_+)$ is controllable and observable if the eigenvalues of $A_+$ are simple and there exists $c>0$ such that
$$
\|C_n\phi_n\|\ge c \qquad \mbox{and} \qquad \|B^\ast_n \psi_n\|\ge c
$$
for those eigenvectors $\phi_n$ and $\psi_n$ of $A_n$ and $A_n^\ast$, respectively, corresponding to eigenvalues in $\overline{\C_+}$ and for all sufficiently large $n\in\N$. Similar analysis also holds if we replace $A$ with $A+\gw $ for a fixed $\gw>0$.
For the numerical illustration, we use the controller design in Section~\ref{sec:Case1} based on a FEM discretization with maximal triangle edge length of $0.25$ units, leading to an approximation with $n=204$. We design a stabilising controller for the filtered system using the algorithm in Section~\ref{sec:RedOrd} with $\gamma_1=\gamma_2=6$ and with a suitable value of the reduction order $r\in \N$. To achieve a predefined stability margin, we complete the controller design for a shifted version of the system, namely $(A_F+0.5,B_F,C_F)$. The final finite-dimensional controller is obtained by augmenting the reduced-order controller with filters as described in Section~\ref{sec:Case1}. To test the capability of the finite-dimensional controller to stabilise the original PDE system we compute the eigenvalues of the closed-loop system consisting of a higher dimensional FEM approximation of the heat equation and the finite-dimensional controller. More precisely, the higher dimensional approximation is formed using the maximal triangle edge length of $0.08$ units, leading to a system with $1854$ state variables.

\begin{figure}[h!]
\begin{center}
\includegraphics[width=0.6\linewidth]{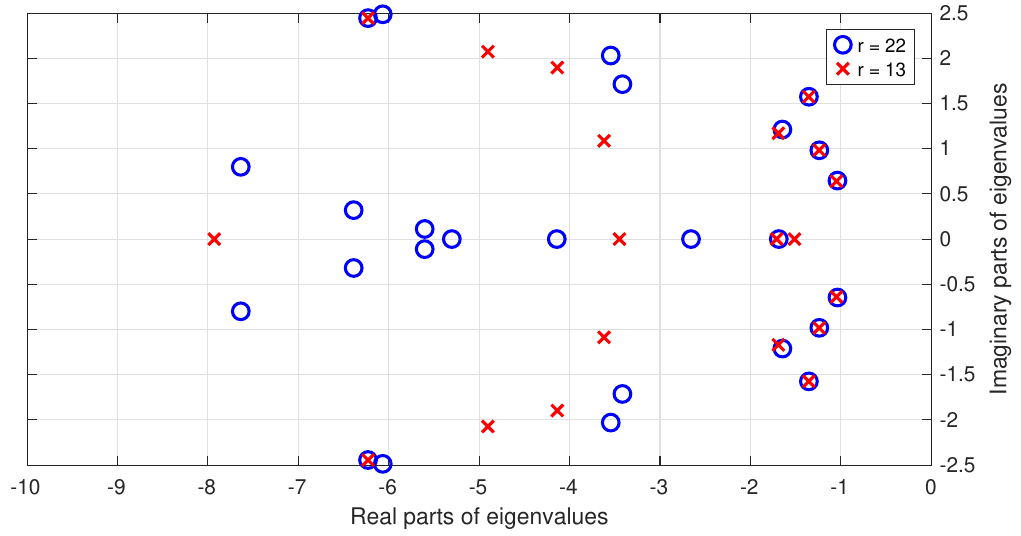}
\end{center}
\caption{Part of the closed-loop spectrum for the stabilised reaction-convection-diffusion equation with $n=204$ and with two reduction orders $r=22$ (blue circles) and $r=13$ (red crosses).}
\label{fig:2DheatCLspec}
\end{figure}

Theorem~\ref{thm:StabContrMild} guarantees stabilisation of the original PDE system provided that the order $n$ of the FEM approximation and the reduction order $r$ are sufficiently high.
Figure~\ref{fig:2DheatCLspec} shows parts of the spectra of the closed-loop systems with two controllers resulting from two different orders of reduction corresponding to parameters $r=22$ and $r=13$. For both values of $r$ the approximated closed-loop system the figure indicates a strict stability margin.

\section*{Acknowledgments}
The authors would like to thank Nicolas Vanspranghe for helpful discussions regarding the well-posedness of abstract differential equations and Petteri Laakkonen for advice on coprime factorizations of transfer functions.

\section*{Declaration of AI use} Generative AI was used for verifying the convergence property of the solutions of algebraic Riccati equations in Remark~\ref{rem:robustness} (not discussed in the paper). It was also used in improving and extending the Matlab simulation codes in Section~\ref{sec:PDEs}. The authors have checked all the results and are solely responsible for the correctness of the material presented in the article.

\end{document}